\documentclass[11pt,a4paper]{article}
\usepackage[T1]{fontenc}
\usepackage[utf8]{inputenc}
\usepackage{lmodern,microtype}
\usepackage{geometry}
\usepackage{amsmath,amssymb,amsthm,mathtools,bm}
\newtheorem{assumption}{Assumption}
\usepackage{booktabs,array,graphicx}
\usepackage{placeins}
\usepackage{enumitem}
\usepackage{xcolor}
\usepackage{hyperref}
\hypersetup{hidelinks}

\usepackage[title]{appendix}

\usepackage{tikz}
\usetikzlibrary{arrows.meta}

\numberwithin{equation}{section}
\newtheorem{theorem}{Theorem}[section]
\newtheorem{lemma}[theorem]{Lemma}
\newtheorem{proposition}[theorem]{Proposition}
\newtheorem{remark}[theorem]{Remark}

\newcommand{\dd}{\,\mathrm d}
\begin{document}

\begin{center}
  {\large\bfseries
  An effective Robin boundary condition for diffusion through thin coatings
  with time-dependent diffusivity: derivation and error estimates
  \par}

  \vspace{0.6em}

  {\normalsize
  Fadoua Boudrari\textsuperscript{a,*},
  Abdessamad Belfakir\textsuperscript{a},
  Abderrahmane Habbal\textsuperscript{a,b},
  and Ahmed Ratnani\textsuperscript{a}
  \par}

  \vspace{0.6em}

  {\small
  \textsuperscript{a}The UM6P Vanguard Center,
  Mohammed VI Polytechnic University, Rabat, Morocco
  \par
  \vspace{0.2em}
  \textsuperscript{b}Université Côte d'Azur, Inria, Nice, France
  \par

  \vspace{0.4em}

  \textsuperscript{*}Corresponding author:
  \href{mailto:Fadoua.BOUDRARI@um6p.ma}{\nolinkurl{Fadoua.BOUDRARI@um6p.ma}}
  \par
  }

\end{center}

\begin{abstract}
We quantify the error of replacing a thin diffusive coating of thickness
$h$ by a time-dependent Robin condition on its outer face. Both exterior
solutions are compared on the same physical domain. Under ideal
partition conditions, we prove estimates uniform in $h$ on fixed time
intervals for smooth geometries in two and three dimensions, regular
prescribed data, and spatially uniform coating diffusivity that is
uniformly positive and Lipschitz in time. The general estimate admits
$H^1$ reduced initial data with zero outer Dirichlet trace without
requiring initial Robin compatibility. It retains separate terms for
the resolved initial discrepancy and the Robin-weighted reduced initial
energy. For Robin-compatible reduced initial families uniformly bounded
in $H^2$, we derive uniform reduced flux bounds with a Robin coefficient
of order $h^{-1}$. Under these assumptions and with exactly prepared resolved initial
data, the exterior concentration error is $O(h^{3/2})$ in
$L^\infty(0,T;L^2)$ and $L^2(0,T;H^1)$, and the cumulative exterior influx
error is $O(h^{3/2})$ uniformly in time. The affine coating reconstruction
error is $O(h^{5/2})$ in the physical space--time $L^2$ norm. A separate
planar result treats finite transfer resistances at both coating faces.
Annular computations illustrate the prepared-data comparison and the
effect of perturbing the resolved exterior initial concentration.
\end{abstract}


\section{Introduction}
\label{sec:introduction}

A thin polymer coating can regulate the transfer of a stored solute
into its surroundings. Controlled-release fertilizers provide a
representative application, in which the coating acts as a transport
barrier between a nutrient reservoir and the surrounding medium
\cite{Kassem2024}. Mathematical descriptions of nutrient release
include mechanistic diffusion models \cite{Irfan2018};
diffusion-based models for coated urea fertilizers are developed,
for example, in \cite{Trinh2015,Kusters2023}.
Retaining the coating as a separate diffusion domain introduces a
spatial scale set by its thickness. Replacing that region by an
effective boundary condition avoids resolving this small scale.
The analytical question is whether the replacement reproduces the
exterior concentration and cumulative transfer with a quantified error.
We study this question when the reservoir concentration is prescribed
and the coating diffusivity varies in time.

Effective conditions for thin diffusive layers have an established
analytical foundation. Early elliptic reinforcement problems address
simultaneous limits of layer thickness and material coefficients
and establish convergence-rate estimates
\cite{BrezisCaffarelliFriedman1980}. Asymptotic expansions,
reconstructions, and approximate boundary conditions are reviewed
in \cite{AuvrayVial2018}. For coated-body heat equations, different
conductivity--thickness scalings yield Dirichlet, Robin, or Neumann
conditions \cite{LiRosencransWangZhang2009}; anisotropic, optimally
aligned coatings also yield nonlocal conditions
\cite{ChenPondWang2012}. Quantitative transient comparisons include
a second-order anisotropic transmission approximation
\cite{CaubetEtAl2017} and corrector estimates for heterogeneous
layers with interface diffusion \cite{GahnJaegerNeussRadu2021}.
These two studies use different membrane scalings: the former takes
normal conductivity proportional to thickness, whereas the latter retains
interface storage and tangential diffusion. Resistance laws,
reconstructions, and quantitative energy comparisons therefore belong
to an existing theory.

Two particularly relevant studies of autonomous coated-body heat
equations in two dimensions are those of Li, Li, and
Wang~\cite{LiLiWang2021} and Meng and Zhou~\cite{MengZhou2025}.
In the outer-Dirichlet setting, Li, Li, and Wang establish error
estimates and lifespans for effective boundary conditions. Although
their initial formulation includes a source, their quantitative error
and lifespan analysis is developed for the source-free problem.
In the outer-Neumann setting, Meng and Zhou obtain estimates
independent of time, retaining a discrepancy at a positive reference
time. Remark~4.3 of
\cite{LiLiWang2021} explains how the reference-time discrepancy in
that paper's estimates can be removed for \(H^1_0\) bulk initial data
extended by zero into the coating. Initial \(H^1\) data and quantified
preparation also occur in \cite{GahnJaegerNeussRadu2021}.
The comparisons in \cite{LiLiWang2021,MengZhou2025} use regularity
estimates for the resolved problem, extensions of effective solutions
into the coating, and interaction estimates. Large-time behavior enters
their lifespan conclusions. Source-dependent lifespan and convergence
questions are treated in \cite{LiLi2022}.

The present work concerns a coating of thickness \(h\) separating
a prescribed reservoir from a diffusive exterior in two or three
space dimensions. Its diffusivity
\(D_{\mathrm m}(t)\) is spatially uniform, Lipschitz in time, and
bounded above and below by positive constants independent of \(h\).
Let \(\Gamma\) be the reservoir boundary, \(M_h\) the coating,
\(\Gamma_h\) its outer face, and \(D_h\) the physical exterior domain.
The reservoir concentration \(c_{\mathrm{int}}(t)\) is prescribed
and spatially uniform. With constant partition coefficients
\(K_{\mathrm{in}},K_{\mathrm{out}}>0\), set
\[
 A(t)=K_{\mathrm{in}}c_{\mathrm{int}}(t),
 \qquad K=K_{\mathrm{out}},
 \qquad b(t)=A(t)/K.
\]
The reduced exterior concentration \(U_h\) satisfies
\[
 D_{\mathrm f}\partial_{\nu_h}U_h
 +\beta_h(t)(U_h-b)=0
 \quad\text{on }\Gamma_h,
 \qquad
 \beta_h(t)=\frac{KD_{\mathrm m}(t)}{h},
\]
where \(D_{\mathrm f}>0\) is the exterior diffusivity and
\(\nu_h\) is the outward normal of \(D_h\).
Both exterior models use the same domain \(D_h\), source, and fixed
outer Dirichlet boundary. This choice isolates the error introduced
by eliminating the coating equation while keeping the exterior
geometry identical. Since \(\beta_h\to\infty\) as \(h\to0\), the
formal limiting condition is Dirichlet. Our approximation target is the
Robin family for positive \(h\), retaining the coating resistance
\(h/D_{\mathrm m}(t)\).

In this work, we establish a quantitative comparison between the resolved
coating problem and its nonautonomous Robin approximation on the same
physical exterior domain. Under the stated assumptions, the comparison
constants are uniform in thickness and the required reduced regularity
is derived from the prescribed data and the reduced initial state.
The estimates separate the resolved initial discrepancy from the
Robin-weighted initial energy of the reduced state.
They admit \(H^1\) reduced initial states without initial Robin
compatibility; additional compatibility and a uniform \(H^2\) bound
yield a sharper estimate. The comparison controls exterior
concentration, affine coating reconstruction, and cumulative exterior
influx.

Under the geometry and prescribed-data assumptions of
Section~\ref{sec:micro}, Theorem~\ref{cmp:thm:main} gives, for reduced
initial data in \(H^1(D_h)\) with zero outer Dirichlet trace,
\begin{equation}
 \sup_{0\le t\le T}\mathcal E_h(t)
 +\int_0^T\mathcal D_h(t)\,dt
 \le C_T\left(E_{h,0}+h^3\mathcal F_T^2+h^2Q_{h,0}\right).
 \label{eq:intro-general}
\end{equation}
Here \(\mathcal E_h\) is the partition-weighted squared \(L^2\)
error of the exterior concentration and affine coating reconstruction,
\(\mathcal D_h\) is the diffusion dissipation, and \(E_{h,0}\) records
their initial mismatch. The quantity \(\mathcal F_T\) contains
prescribed-data norms. The initial form energy \(Q_{h,0}\), defined
in \eqref{eq:initial-form-energy}, contains the gradient energy of
\(U_{h,0}-b(0)\Psi\) and the squared \(L^2(\Gamma_h)\)
boundary-value mismatch weighted by \(\beta_h(0)\asymp h^{-1}\),
where \(\Psi\) is a fixed boundary lifting. Uniform \(H^1\) control
therefore need not give bounded
\(Q_{h,0}\). No initial Robin normal-derivative condition is imposed
in \eqref{eq:intro-general}. For each fixed \(T\), \(C_T\) is
independent of \(h\) within the stated coefficient and geometry class.

For a uniformly \(H^2\)-bounded, initially Robin-compatible reduced
family, the theorem yields the stronger bound
\begin{equation}
 \sup_{0\le t\le T}\mathcal E_h(t)
 +\int_0^T\mathcal D_h(t)\,dt
 \le C_T\left(E_{h,0}+h^3\mathcal N_T^2\right),
 \label{eq:intro-energy}
\end{equation}
where \(\mathcal N_T\) additionally contains the uniform initial
\(H^2\) bound. For such a reduced initial family and exactly prepared
resolved initial data (\(E_{h,0}=0\)), the exterior error is
\(O(h^{3/2})\) in \(L^\infty(0,T;L^2(D_h))\) and
\(L^2(0,T;H^1(D_h))\), the physical coating
\(L^2(0,T;L^2(M_h))\) reconstruction error is \(O(h^{5/2})\), and
the error in cumulative exterior influx is \(O(h^{3/2})\), uniformly
on \([0,T]\).
Further initialization regimes and the relation between physical
and rescaled coating norms are described in
Remark~\ref{rem:initial-energy-preparation-scope}.
The prescribed-data, geometry and coefficient assumptions remain
unchanged when the reduced initial-data requirements are weakened.

The analytical issue is the uniform reduced regularity required
along \(\beta_h(t)\asymp h^{-1}\). Nonautonomous Robin regularity is
an established subject \cite{ArendtMonniaux2016}. Here the estimates
must remain uniform over the domains \(D_h\) and as \(\beta_h\)
grows like \(h^{-1}\); the absolute size of \(\beta_h'\) may grow
at the same rate.
For compatible data, we derive
\begin{equation}
 \|\widehat J_h\|_{L^2(0,T;H^1(\Gamma))}
 +\sqrt h\,\|\partial_t\widehat J_h\|_{L^2(0,T;L^2(\Gamma))}
 \le C_T\mathcal N_T,
 \label{eq:intro-flux}
\end{equation}
where \(J_h=\beta_h(b-U_h|_{\Gamma_h})
=D_{\mathrm f}\partial_{\nu_h}U_h\) and \(\widehat J_h\) is its
normal-coordinate pullback to \(\Gamma\).
The stated autonomous coated-body comparisons in
\cite{LiLiWang2021,MengZhou2025} do not directly supply this estimate
for the time-dependent, finite-\(h\) Robin target.

A fixed lifting and uniform elliptic estimates, combined with the
relative variation bound
\(\lvert\beta_h'\rvert\le
\|D_{\mathrm m}'/D_{\mathrm m}\|_{L^\infty(0,T)}\beta_h\),
valid almost everywhere in time, provide the reduced regularity
required for the comparison.
Exact interface matching and the coating Poincar\'e inequality
then control the reconstruction error through a weighted energy
estimate. General \(H^1\) initialization is treated by separating
the prescribed-data and initial-state contributions and combining
regularization with reconstruction stability.
No thickness-uniform \(H^2\) bound on the resolved concentrations
is assumed.

Cumulative exterior influx measures transfer through \(\Gamma_h\)
and is controlled through weak balance and the exterior error estimate.
Release through the reservoir face \(\Gamma\) also accounts for
changes in coating storage. The estimates concern fixed finite time
intervals.

The principal curved comparison uses ideal partition conditions.
Section~\ref{sec:planar} treats finite transfer resistances separately
under its own compatible-data hypotheses. The annular computations
assess the compatible-data comparison and resolved initial discrepancy
for nonradial data and time-dependent diffusivity; they do not test
removal of reduced initial Robin compatibility.

Sections~\ref{sec:micro}--\ref{sec:comparison-proof} formulate and prove
the physical-interface comparison. Section~\ref{sec:planar} presents the planar results,
Section~\ref{sec:numerical} gives the numerical assessment, and
Section~\ref{sec:concluding-remarks} summarizes the main findings and
discusses the scope of the results.
Appendix~\ref{app:uniform-robin} proves the uniform elliptic estimates.

\section{Geometry and the resolved diffusion problem}
\label{sec:micro}

\subsection{Geometry and uniform inequalities}

\begin{assumption}[Geometry]
\label{ass:geometry}
Let $d\in\{2,3\}$. Let $\Omega_{\mathrm g}$ and
$\Omega_{\mathrm{out}}$ be bounded domains with $C^5$ boundaries and
$\overline{\Omega_{\mathrm g}}\subset\Omega_{\mathrm{out}}$. Set
\[
 \Gamma=\partial\Omega_{\mathrm g},\qquad
 \Gamma_D=\partial\Omega_{\mathrm{out}},\qquad
 \Omega=\Omega_{\mathrm{out}}
       \setminus\overline{\Omega_{\mathrm g}},
 \qquad
 \partial\Omega=\Gamma\mathbin{\dot\cup}\Gamma_D.
\]
Assume that $\Omega$ is connected. The normal $n$ on $\Gamma$ points
from the reservoir into $\Omega$. Choose a fixed tubular radius
$\rho_*>0$ such that
\begin{equation}
 \Phi(s,r)=s+rn(s),
 \qquad s\in\Gamma,\quad 0\le r<\rho_*,
 \label{eq:normalmap}
\end{equation}
is injective and its image is separated from $\Gamma_D$ after
restricting to $0\le r\le\rho_*/2$. For a sufficiently small fixed
$h_0<\rho_*/4$, and $0<h<h_0$, define
\begin{equation}
 M_h=\Phi(\Gamma\times(0,h)),\qquad
 \Gamma_h=\Phi(\Gamma,h),\qquad
 D_h=\Omega\setminus\overline{M_h}.
 \label{eq:domains}
\end{equation}
Choose $h_0$ so that every $D_h$ is connected.
\end{assumption}

The tubular construction is standard; see, for example,
\cite{Lee2012}. The domain $\Omega$ contains the coating and exterior,
whereas $D_h$ is the physical exterior used by both the resolved and
reduced exterior problems. All domains are fixed in time. At
$x=\Phi(s,h)$, the coating-to-exterior normal is $n_h(x)=n(s)$, and
the outward normal of $D_h$ is
\begin{equation}
 \nu_h(\Phi(s,h))=-n(s).
 \label{eq:normal-sign}
\end{equation}
At the reservoir face, the outward normal of the coating is $-n$.

With the convention $S=D_\Gamma n$ for the shape operator, the
tangential differential of $\Phi$ is $I+rS$. Write
\[
 \mathfrak j(s,r)=\det(I+rS(s)).
\]

The determinant in this definition is taken on the tangent space
\(T_s\Gamma\).
After decreasing $\rho_*$ if necessary, there are constants
$c,C>0$ such that
\begin{equation}
 c\le\mathfrak j(s,r)\le C,\qquad
 \|(I+rS)^{-1}\|\le C,
 \quad s\in\Gamma,\quad 0\le r\le\rho_*/2.
 \label{eq:collar-bounds}
\end{equation}
In particular,
$dx=\mathfrak j(s,r)\,dS(s)\,dr$ in the collar and
$dS_h=\mathfrak j(s,h)\,dS$ on $\Gamma_h$.
Signed-distance coordinate formulas are discussed in
\cite{HesterVasil2023}; throughout we use the convention
$S=D_\Gamma n$.

Set
\[
 V_h=\{v\in H^1(D_h):v|_{\Gamma_D}=0\},
 \qquad
 V_0=H_0^1(\Omega).
\]
The trace and Poincar\'e inequalities on a fixed smooth domain
\cite{Evans2010} give the following uniform versions.

\begin{lemma}[Uniform trace and Poincar\'e inequalities]
\label{lem:uniform-basic}
There is a constant $C$, independent of $h\in(0,h_0)$, such that
\begin{align}
 \|v\|_{L^2(D_h)}
 &\le C\|\nabla v\|_{L^2(D_h)},
 &&v\in V_h,
 \label{eq:uniform-poincare}\\
 \|v\|_{L^2(\Gamma_h)}
 &\le C\|v\|_{H^1(D_h)},
 &&v\in H^1(D_h).
 \label{eq:uniform-trace}
\end{align}
For $w\in H^1(M_h)$ with $w|_\Gamma=0$,
\begin{equation}
 \|w\|_{L^2(M_h)}
 \le Ch\|\partial_r w\|_{L^2(M_h)}
 \le Ch\|\nabla w\|_{L^2(M_h)}.
 \label{eq:thin-poincare}
\end{equation}
\end{lemma}

\begin{proof}
Choose a smooth cutoff $\chi$ with $0\le\chi\le1$, equal to one
near $r=0$ and zero for $r\ge\rho_*/2$. In the collar define
\[
 T_h(\Phi(s,r))=\Phi(s,r+h\chi(r)),
\]
and extend $T_h$ by the identity outside the collar. For sufficiently
small $h_0$, $1+h\chi'(r)$ is uniformly positive. Thus
$T_h:\Omega\to D_h$ is a diffeomorphism, equal to the identity near
$\Gamma_D$, with uniformly bounded first derivatives and inverse
derivatives, and with volume and surface Jacobians uniformly bounded
above and below. Pullback by $T_h$ and the fixed-domain trace inequality
and Poincar\'e inequality for functions vanishing on $\Gamma_D$ prove
\eqref{eq:uniform-poincare}--\eqref{eq:uniform-trace}.

For \eqref{eq:thin-poincare}, apply the fundamental theorem of calculus
and Cauchy--Schwarz to
\[
 w(\Phi(s,r))
 =\int_0^r\partial_\tau w(\Phi(s,\tau))\,d\tau,
\]
then integrate using \eqref{eq:collar-bounds}. The argument extends to
$H^1$ functions by density.
\end{proof}

The maps $T_h$ are used to establish uniform geometric estimates.
The exterior concentrations themselves will be compared directly
on $D_h$.

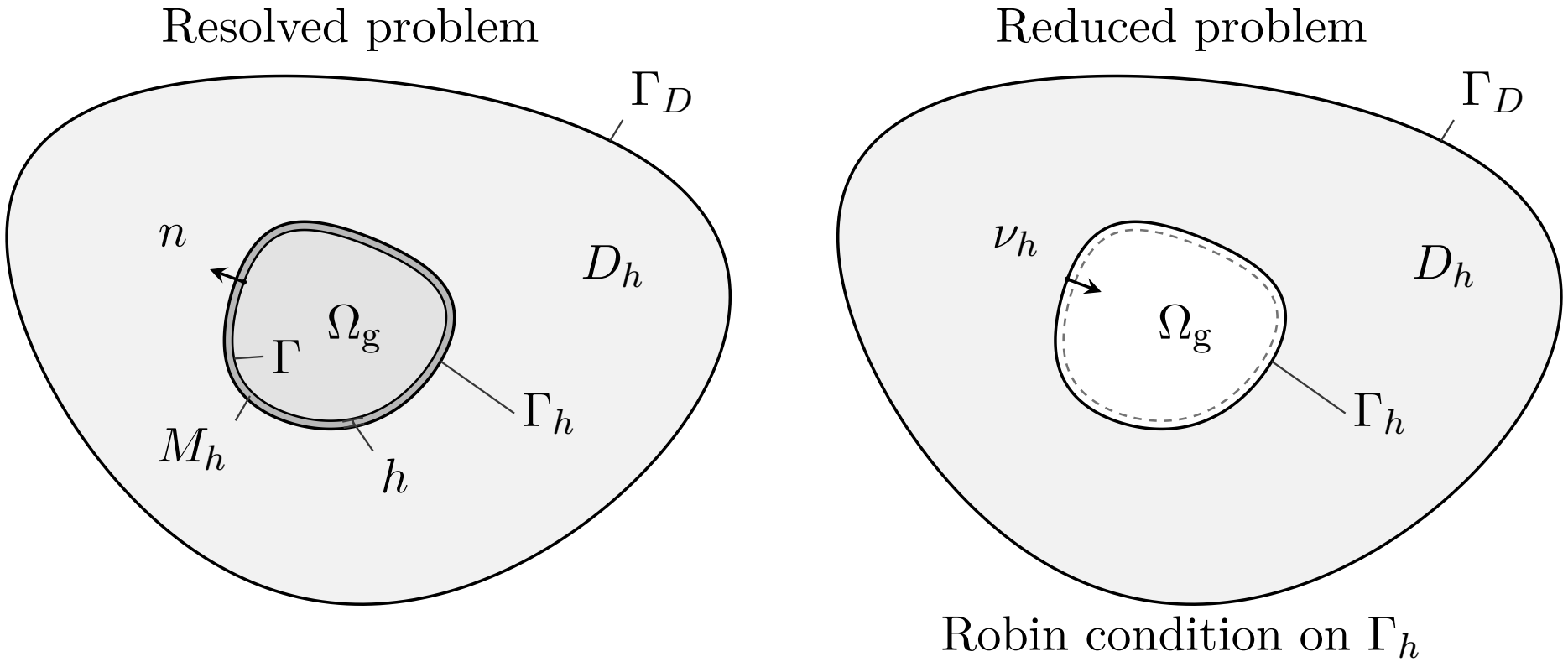
\begin{figure}[t]
\centering
\begin{tikzpicture}[
  x=1.40cm,y=1.40cm,
  boundary/.style={draw=black,line width=.66pt},
  core boundary/.style={draw=black,line width=.49pt},
  former boundary/.style={draw=black!55,line width=.49pt,
    dash pattern=on 1.8pt off 1.6pt},
  leader/.style={draw=black!78,line width=.43pt},
  vector/.style={->,>=stealth,draw=black,line width=.66pt},
  label text/.style={text=black,font=\normalsize,inner sep=1.5pt},
  heading/.style={text=black,font=\normalsize},
  every plot/.style={variable=\angle,domain=0:357,samples=120,smooth cycle},
  declare function={
    gx(\a) = -.10 + .75*(.80*cos(\a) + .052*cos(2*\a) + .022*sin(3*\a));
    gy(\a) =  .02 + .75*(.71*sin(\a) - .033*sin(2*\a) + .026*cos(3*\a));
    tx(\a) = -.80*sin(\a) - .104*sin(2*\a) + .066*cos(3*\a);
    ty(\a) =  .71*cos(\a) - .066*cos(2*\a) - .078*sin(3*\a);
    nx(\a) = ty(\a)/veclen(tx(\a),ty(\a));
    ny(\a) = -tx(\a)/veclen(tx(\a),ty(\a));
    sx(\a,\r) = gx(\a) + \r*nx(\a);
    sy(\a,\r) = gy(\a) + \r*ny(\a);
    dx(\a) = .02 + 2.02*cos(\a) + .13*sin(2*\a) + .085*cos(2*\a);
    dy(\a) = .055 + 1.48*sin(\a) + .115*cos(2*\a) - .14*cos(\a);
  }
]
  \def\coatingwidth{.046}
  \def\normallength{.205}
  \def\normalangle{154}

  \foreach \reduced/\panelshift in {0/0,1/4.68}{
    \begin{scope}[shift={(\panelshift,0)}]
      \path[boundary,fill=black!5] plot ({dx(\angle)},{dy(\angle)});

      \ifnum\reduced=0\relax
        \path[boundary,fill=black!28]
          plot ({sx(\angle,\coatingwidth)},{sy(\angle,\coatingwidth)});
        \path[core boundary,fill=black!11]
          plot ({gx(\angle)},{gy(\angle)});
        \node[heading] at (0,1.69) {Resolved problem};
      \else
        \path[boundary,fill=white]
          plot ({sx(\angle,\coatingwidth)},{sy(\angle,\coatingwidth)});
        \draw[former boundary] plot ({gx(\angle)},{gy(\angle)});
        \node[heading] at (0,1.69) {Reduced problem};
      \fi

      \node[label text] at (.025,.005) {$\Omega_{\mathrm g}$};
      \node[label text] at (1.48,.36) {$D_h$};

      \node[label text] (outerlabel) at (1.76,1.34) {$\Gamma_D$};
      \draw[leader] (outerlabel.south west) -- ({dx(49)},{dy(49)});

      \node[label text] (interfacelabel) at (1.12,-.47) {$\Gamma_h$};
      \draw[leader] (interfacelabel.west)
        -- ({sx(338,\coatingwidth)},{sy(338,\coatingwidth)});

      \coordinate (corepoint) at ({gx(\normalangle)},{gy(\normalangle)});
      \coordinate (coatingpoint) at
        ({sx(\normalangle,\coatingwidth)},{sy(\normalangle,\coatingwidth)});

      \ifnum\reduced=0\relax
        \draw[vector] (corepoint)
          -- ({sx(\normalangle,\normallength)},{sy(\normalangle,\normallength)});
        \fill[black] (corepoint) circle[radius=.62pt];
        \node[label text] at (-1.00,.53) {$n$};

        \node[label text] (corelabel) at (-.36,-.15) {$\Gamma$};
        \draw[leader] (corelabel.west) -- ({gx(197)},{gy(197)});

        \node[label text] (coatinglabel) at (-.89,-.67) {$M_h$};
        \draw[leader] (coatinglabel.north east) -- ({sx(223,.5*\coatingwidth)},{sy(223,.5*\coatingwidth)});

        \draw[leader,|-|] ({gx(283)},{gy(283)})
          -- ({sx(283,\coatingwidth)},{sy(283,\coatingwidth)});
        \node[label text] (thicknesslabel) at (.25,-.82) {$h$};
        \draw[leader] (thicknesslabel.north west)
          -- ({sx(283,.5*\coatingwidth)},{sy(283,.5*\coatingwidth)});
      \else
        \draw[vector] (coatingpoint)
          -- ({sx(\normalangle,\coatingwidth-\normallength)},
              {sy(\normalangle,\coatingwidth-\normallength)});
        \fill[black] (coatingpoint) circle[radius=.62pt];
        \node[label text] at (-.93,.50) {$\nu_h$};
        \node[heading] at (0,-1.73) {Robin condition on $\Gamma_h$};
      \fi
    \end{scope}
  }
\end{tikzpicture}
\caption{Schematic comparison on the common exterior domain $D_h$ (light gray).
In the resolved problem, the thin coating $M_h$ is shown between $\Gamma$ and
$\Gamma_h$. The reduced problem represents the coating by a Robin condition on
$\Gamma_h$. The dashed curve marks the reservoir boundary $\Gamma$.
Dimensions are schematic.}
\label{fig:geometry}
\end{figure}
\subsection{Coefficients and prescribed data}

\begin{assumption}[Coefficients and data]
\label{ass:coefficients-data}
Fix $T>0$, constants $D_f,K_{\mathrm{in}},K_{\mathrm{out}}>0$, and
$0<D_*\le D^*$. Assume
\begin{gather}
 D_m\in W^{1,\infty}(0,T),\qquad
 D_*\le D_m(t)\le D^*
 \quad\text{for a.e. }t,
 \label{eq:diffusivity-data}\\
 A:=K_{\mathrm{in}}c_{\mathrm{int}}\in H^2(0,T),\qquad
 f\in H^1(0,T;L^2(\Omega))
       \cap L^2(0,T;H^1(\Omega)).
 \label{eq:prescribed-data}
\end{gather}
The function $A$ is spatially uniform, and these coefficients and
prescribed functions are independent of $h$. Write
$K=K_{\mathrm{out}}$ and $b=A/K$.
The resolved initial data satisfy
\[
 c_{m,0}^h\in L^2(M_h),\qquad
 c_{f,0}^h\in L^2(D_h).
\]
\end{assumption}

The partition coefficients are coating concentration divided by the
adjoining bulk concentration. Flux continuity excludes interfacial storage
and reaction. The reservoir concentration is prescribed; no
reservoir-depletion equation is included. Transport in the coating is purely diffusive,
with ideal partition at its faces. Both exterior models use the
restriction of the same source $f$ to $D_h$. The regularity in
\eqref{eq:prescribed-data} is imposed for the later comparison
estimates; weak well-posedness below uses only $A\in H^1(0,T)$ and
$f\in L^2(0,T;L^2(\Omega))$. The general and stronger reduced initial-data classes
will be specified with the reduced problem.

\subsection{The resolved problem}

The coating and exterior concentrations satisfy
\begin{equation}
\left\{
\begin{aligned}
 \partial_t c_m^h-D_m(t)\Delta c_m^h&=0
 &&\text{in }M_h\times(0,T),\\
 \partial_t c_f^h-D_f\Delta c_f^h&=f
 &&\text{in }D_h\times(0,T),\\
 c_m^h&=A
 &&\text{on }\Gamma\times(0,T),\\
 c_f^h&=0
 &&\text{on }\Gamma_D\times(0,T),\\
 c_m^h&=Kc_f^h
 &&\text{on }\Gamma_h\times(0,T),\\
 D_m\partial_r c_m^h+D_f\partial_{\nu_h}c_f^h&=0
 &&\text{on }\Gamma_h\times(0,T),\\
 c_m^h(0)&=c_{m,0}^h
 &&\text{in }M_h,\\
 c_f^h(0)&=c_{f,0}^h
 &&\text{in }D_h.
\end{aligned}
\right.
\label{eq:resolved}
\end{equation}
When classical traces exist, the flux taken positive into the
exterior is
\begin{equation}
 J_{\mathrm{full}}^h
 =-D_m\partial_r c_m^h
 =D_f\partial_{\nu_h}c_f^h
 \quad\text{on }\Gamma_h.
 \label{eq:resolved-flux}
\end{equation}
For weak solutions, flux continuity is encoded by the variational
formulation below. No boundary or interface trace is required of
the $L^2$ initial data.

\subsection{Weighted weak formulation and well-posedness}

Define the partition-scaled variable
\[
 q^h=
 \begin{cases}
  c_m^h/K&\text{in }M_h,\\
  c_f^h&\text{in }D_h,
 \end{cases}
 \qquad
 \rho_h=
 \begin{cases}
  K&\text{in }M_h,\\
  1&\text{in }D_h,
 \end{cases}
\]
and
\[
 a_h(x,t)=
 \begin{cases}
  KD_m(t)&x\in M_h,\\
  D_f&x\in D_h.
 \end{cases}
\]
Partition continuity makes $q^h$ continuous across the interface in
the Sobolev trace sense. Its boundary values are $b$ on $\Gamma$
and zero on $\Gamma_D$. Equip $H_h=L^2(\Omega)$ with
\[
 (u,v)_{H_h}=\int_\Omega\rho_huv\,dx,
 \qquad
 \mathfrak a_h(t;u,v)
 =\int_\Omega a_h(x,t)\nabla u\cdot\nabla v\,dx.
\]
Define the weighted embedding $\mathcal M_h:H_h\to V_0'$ by
\[
 \langle\mathcal M_h z,\varphi\rangle_{V_0',V_0}
 =\int_\Omega\rho_hz\varphi\,dx,
 \qquad z\in H_h,\quad\varphi\in V_0.
\]
The norms of $H_h$ and $L^2(\Omega)$ are uniformly equivalent.
Time derivatives below use this weighted embedding. No action of
multiplication by the discontinuous weight on $V_0$ is required.
On $V_0=H_0^1(\Omega)$, the form is bounded and coercive,
uniformly in $h$:
\[
 |\mathfrak a_h(t;u,v)|
 \le C\|u\|_{H^1(\Omega)}\|v\|_{H^1(\Omega)},
 \qquad
 \mathfrak a_h(t;v,v)
 \ge c\|v\|_{H^1(\Omega)}^2.
\]

Choose a fixed $\Psi\in C^\infty(\mathbb R^d)$ equal to one in a
neighborhood of
$\Gamma\cup\bigcup_{0<h<h_0}M_h$
and zero near $\Gamma_D$, decreasing $h_0$ if necessary.
Set $z^h=q^h-b\Psi$. Then $z^h$ has homogeneous boundary values
and its weak equation is
\begin{equation}
 \left\langle
   \partial_t(\mathcal M_hz^h),\varphi
 \right\rangle_{V_0',V_0}
 +\mathfrak a_h(t;z^h,\varphi)
 =\mathcal F_h(t)[\varphi],
 \qquad \varphi\in V_0,
 \label{eq:resolved-weak}
\end{equation}
where
\begin{equation}
\begin{aligned}
 \mathcal F_h(t)[\varphi]
 ={}&\int_{D_h}f\varphi\,dx
 -b'(t)\int_\Omega\rho_h\Psi\varphi\,dx\\
 &-b(t)\int_\Omega
      a_h\nabla\Psi\cdot\nabla\varphi\,dx.
\end{aligned}
\label{eq:resolved-load}
\end{equation}
The first term on the left-hand side of \eqref{eq:resolved-weak} pairs
the distributional time derivative of $\mathcal M_hz^h$ in $V_0'$ with
$\varphi$. For smooth functions, this term equals
$\int_\Omega\rho_h\partial_t z^h\,\varphi\,dx$.
The initial value is
\[
 z^h(0)=q_0^h-b(0)\Psi,
\]
where
\[
 q_0^h(x)=
 \begin{cases}
  c_{\mathrm m,0}^h(x)/K, & x\in M_h,\\
  c_{\mathrm f,0}^h(x), & x\in D_h.
 \end{cases}
\]

\begin{proposition}[Resolved weak solution]
\label{prop:resolved-wellposed}
Under Assumption~1, retain the fixed positive constants of
Assumption~2 and assume only
\(D_{\mathrm m}\in L^\infty(0,T)\) with
\(D_*\le D_{\mathrm m}\le D^*\) almost everywhere,
\(A\in H^1(0,T)\), and
\(f\in L^2(0,T;L^2(\Omega))\).
Then each resolved initial pair in
\(L^2(M_h)\times L^2(D_h)\) determines a unique weak solution satisfying
\[
 z^h\in L^2(0,T;V_0)\cap C([0,T];H_h),
 \qquad
 \partial_t(\mathcal M_hz^h)\in L^2(0,T;V_0').
\]
Moreover,
\begin{equation}
\begin{aligned}
 &\sup_{0\le t\le T}\|z^h(t)\|_{H_h}^2
 +\int_0^T\|z^h(t)\|_{H^1(\Omega)}^2\,dt\\
 &\qquad\le C_T\left(
   \|q_0^h-b(0)\Psi\|_{H_h}^2
   +\|f\|_{L^2(0,T;L^2(\Omega))}^2
   +\|b\|_{H^1(0,T)}^2
 \right),
\end{aligned}
\label{eq:resolved-energy}
\end{equation}
where $C_T$ is independent of $h$.
\end{proposition}

\begin{proof}
The weight $\rho_h$ is time-independent and uniformly positive
and bounded. The form $\mathfrak a_h$ is measurable in time,
uniformly bounded, and uniformly coercive. By
\eqref{eq:resolved-load},
\[
 \|\mathcal F_h\|_{L^2(0,T;V_0')}
 \le C\left(
   \|f\|_{L^2(0,T;L^2(\Omega))}
   +\|b\|_{H^1(0,T)}
 \right),
\]
with $C$ independent of $h$. The coercive-form evolution theorem
\cite{LionsMagenes1972} gives existence, uniqueness, and continuity
in $H_h$. In the Gelfand triple
\(V_0\hookrightarrow H_h\hookrightarrow V_0'\), the second embedding
is given by \(\mathcal M_h\). Consequently, the energy identity reads
\[
 \begin{aligned}
 \frac12\frac{d}{dt}\|z^h(t)\|_{H_h}^2
 &=\bigl\langle\partial_t(\mathcal M_h z^h)(t),z^h(t)
   \bigr\rangle_{V_0',V_0}\\
 &=\mathcal F_h(t)[z^h(t)]
   -a_h(t;z^h(t),z^h(t))
 \end{aligned}
\]
for almost every \(t\in(0,T)\).
Integrating this identity and using Young's inequality and the uniform
coercivity gives the stated energy estimate.

Testing by functions supported in either region recovers the two
bulk equations. The single-variable formulation enforces partition
continuity, and its weak conormal balance gives flux continuity
on $\Gamma_h$.
\end{proof}

The partition-scaled concentration and its homogeneous lifting satisfy
\[
 q^h\in L^2(0,T;H^1(\Omega)),\qquad
 z^h\in L^2(0,T;H_0^1(\Omega)).
\]
The comparison argument uses this weak resolved solution without assuming
uniform $H^2$ bounds in $h$ for $c_m^h$ or $c_f^h$.


\section{Robin approximation and main comparison theorem}
\label{sec:reduced}

We retain the geometry and notation of Section~\ref{sec:micro}.
The coating is represented by a Robin condition on its physical outer
surface $\Gamma_h$. The resolved and reduced exterior concentrations
are therefore compared on the same domain $D_h$. We first define the
approximation and its reconstruction, then state the data assumptions
and the quantitative comparison. The proof is given in
Section~\ref{sec:comparison-proof}.

\subsection{Robin model and coating reconstruction}
\label{sec:derivation}

In the tubular coordinates of \eqref{eq:normalmap}, the Laplacian has
the decomposition
\begin{equation}
 \Delta z
 =\partial_{rr}z+H(s,r)\partial_rz+\Delta_{\Gamma_r}z,
 \qquad
 H(s,r)=\partial_r\log\mathfrak j(s,r),
 \qquad
 \Gamma_r=\Phi(\Gamma,r).
 \label{eq:laplace}
\end{equation}
Here $\Delta_{\Gamma_r}$ is the Laplace--Beltrami operator on the
parallel surface, and $H$ is the sum of its principal curvatures with
the normal convention of Section~\ref{sec:micro}; see
\cite{HesterVasil2023}. With $y=r/h$ and
$\widehat c_m^h(s,y,t)=c_m^h(\Phi(s,hy),t)$, the coating equation becomes
\begin{equation}
 -\partial_{yy}\widehat c_m^h
 +\frac{h^2}{D_m(t)}\partial_t\widehat c_m^h
 -hH(s,hy)\partial_y\widehat c_m^h
 -h^2\Delta_{\Gamma_{hy}}\widehat c_m^h=0.
 \label{eq:scaled}
\end{equation}
Surface operators in this expression are interpreted through the
normal-coordinate identification. For weak solutions,
\eqref{eq:scaled} is understood in the distributional sense.
Retaining the normal balance gives an affine profile with endpoint
values $A(t)$ and $K U_h(\Phi(s,h),t)$. This motivates the boundary condition below;
the error made by this approximation is quantified by
Theorem~\ref{cmp:thm:main}.

Set $\beta_h(t)=KD_m(t)/h$ and $b(t)=A(t)/K$, as above. The reduced
problem is
\begin{equation}
\left\{
\begin{aligned}
 \partial_tU_h-D_f\Delta U_h&=f
 &&\text{in }D_h\times(0,T),\\
 D_f\partial_{\nu_h}U_h+\beta_h(t)(U_h-b)&=0
 &&\text{on }\Gamma_h\times(0,T),\\
 U_h&=0
 &&\text{on }\Gamma_D\times(0,T),\\
 U_h(0)&=U_{h,0}
 &&\text{in }D_h.
\end{aligned}
\right.
\label{eq:reduced}
\end{equation}
On the space $V_h$ defined in Section~\ref{sec:micro}, write
\begin{align}
 \mathfrak r_h(t;u,v)
 &=D_f\int_{D_h}\nabla u\cdot\nabla v\,dx
   +\beta_h(t)\int_{\Gamma_h}uv\,dS,
 \label{eq:reduced-form}\\
 \ell_h(t)[v]
 &=\int_{D_h}fv\,dx
   +\beta_h(t)b(t)\int_{\Gamma_h}v\,dS.
 \label{eq:reduced-load}
\end{align}
The weak equation is
\[
 \langle\partial_tU_h,v\rangle_{V_h',V_h}
 +\mathfrak r_h(t;U_h,v)
 =\ell_h(t)[v],
 \qquad v\in V_h.
\]

\begin{proposition}[Reduced weak solution]
\label{prop:reduced-wellposed}
Under Assumptions~\ref{ass:geometry} and
\ref{ass:coefficients-data}, each $U_{h,0}\in L^2(D_h)$ determines,
for fixed $h>0$, a unique weak solution
\[
 U_h\in L^2(0,T;V_h)
 \cap H^1(0,T;V_h')
 \cap C([0,T];L^2(D_h)).
\]
\end{proposition}

\begin{proof}
For fixed $h$, the trace inequality makes $\mathfrak r_h$ bounded
and $\ell_h\in L^2(0,T;V_h')$. Uniform Poincar\'e and
$\beta_h\ge0$ give coercivity. The forms are measurable in time,
so the coercive-form evolution theorem \cite{LionsMagenes1972}
gives the result.
\end{proof}

For uniform estimates we use the fixed lifting $\Psi$ from
Section~\ref{sec:micro}. Since $\Psi=1$ near every $\Gamma_h$, the
function $v_h=U_h-b\Psi$ satisfies homogeneous Robin data and
\begin{equation}
 \partial_tv_h-D_f\Delta v_h
 =G_h:=f-b'\Psi+D_fb\Delta\Psi
 \quad\text{in }D_h\times(0,T).
 \label{eq:reduced-lifted-source}
\end{equation}
This removes the large inhomogeneous boundary load from the estimates.
Although $\beta_h$ diverges as $h\to0$, its relative variation satisfies
\begin{equation}
 |\beta_h'(t)|\le M_D\beta_h(t),
 \qquad
 M_D=\|D_m'/D_m\|_{L^\infty(0,T)}.
 \label{eq:relative-robin}
\end{equation}
The approximation target remains the Robin problem for positive $h$;
its corresponding limiting boundary condition is Dirichlet.

The reduced flux, positive into the exterior, and its normal-coordinate
pullback are
\begin{equation}
 J_h=\frac{D_m(t)}h
       \bigl(A-KU_h|_{\Gamma_h}\bigr)
       =D_f\partial_{\nu_h}U_h,
 \qquad
 \widehat J_h(s,t)=J_h(\Phi(s,h),t).
 \label{eq:reduced-flux}
\end{equation}
The conormal equality is interpreted through the Robin condition;
the additional regularity used below is established in
Section~\ref{sec:comparison-proof}. Define
\begin{equation}
 p_h(\Phi(s,r),t)
 =A(t)-\frac r{D_m(t)}\widehat J_h(s,t),
 \qquad 0<r<h.
 \label{eq:reconstruction}
\end{equation}
It has the exact matching properties
\begin{equation}
 p_h|_\Gamma=A,\qquad
 p_h|_{\Gamma_h}=KU_h|_{\Gamma_h},\qquad
 -D_m\partial_rp_h|_{\Gamma_h}=J_h.
 \label{eq:reconstruction-matching}
\end{equation}
The last two identities hold on the physical interface $\Gamma_h$.

\subsection{Initial data and comparison quantities}
\label{sec:initial-comparison}

\begin{assumption}[Reduced initial family]
\label{ass:reduced-initial}
For each \(h\in(0,h_0)\), let \(U_{h,0}\in V_h\), where
\[
V_h=\{v\in H^1(D_h):v|_{\Gamma_D}=0\}.
\]
No initial Robin condition on \(\Gamma_h\) is imposed for the general
comparison.
\end{assumption}

Let \(\Psi\) be the fixed lifting from Section~\ref{sec:micro} and set
\[
v_{h,0}=U_{h,0}-b(0)\Psi|_{D_h}.
\]
Define the initial form energy by
\begin{align}
Q_{h,0}
&:=\mathfrak r_h(0;v_{h,0},v_{h,0})
\label{eq:initial-form-energy}\\
&=D_f\|\nabla(U_{h,0}-b(0)\Psi)\|_{L^2(D_h)}^2
+\beta_h(0)\|U_{h,0}|_{\Gamma_h}-b(0)\|_{L^2(\Gamma_h)}^2.
\notag
\end{align}
Here \(\mathfrak r_h\) is the reduced Robin form of Section~\ref{sec:derivation}. The quantity
\(Q_{h,0}\) is finite for every fixed \(h\); its dependence on \(h\)
will remain explicit. Define the prescribed-data norm
\begin{equation}
\mathcal F_T^2
=\|A\|_{H^2(0,T)}^2
+\|f\|_{H^1(0,T;L^2(\Omega))}^2
+\|f\|_{L^2(0,T;H^1(\Omega))}^2.
\label{eq:prescribed-data-norm}
\end{equation}

For the stronger comparison, we additionally require
\begin{equation}
\begin{gathered}
U_{h,0}\in H^2(D_h),\qquad
D_f\partial_{\nu_h}U_{h,0}
+\beta_h(0)(U_{h,0}-b(0))=0
\quad\text{on }\Gamma_h,\\
\sup_{0<h<h_0}\|U_{h,0}\|_{H^2(D_h)}<\infty.
\end{gathered}
\label{eq:reduced-initial}
\end{equation}
The Robin identity is understood in \(H^{1/2}(\Gamma_h)\); the outer
Dirichlet condition is already included in \(U_{h,0}\in V_h\).
Under~\eqref{eq:reduced-initial}, put
\begin{equation}
\mathcal N_T^2
=\mathcal F_T^2+
\sup_{0<h<h_0}\|U_{h,0}\|_{H^2(D_h)}^2.
\label{eq:comparison-data}
\end{equation}

For the general \(H^1\) initial state, define the initial coating
reconstruction by endpoint interpolation:
\begin{equation}
p_{h,0}(\Phi(s,r))
=A(0)+\frac rh
\left(K(U_{h,0}|_{\Gamma_h})(\Phi(s,h))-A(0)\right),
\qquad 0<r<h.
\label{eq:initial-affine-reconstruction}
\end{equation}
The \(H^1\) trace theorem and the collar Jacobian bounds give
\(p_{h,0}\in L^2(M_h)\). This definition requires no initial
conormal derivative. For each fixed \(h\), Lemma~\ref{lem:s4-low},
applied to the lifted problem~\eqref{eq:reduced-lifted-source}, gives
\(U_h\in C([0,T];H^1(D_h))\). Using~\eqref{eq:reduced-flux},
the reconstruction~\eqref{eq:reconstruction} can be written as
endpoint interpolation. Continuity of the trace and reconstruction
maps therefore gives \(p_h\in C([0,T];L^2(M_h))\) and
\(p_h(0)=p_{h,0}\).

The resolved initial data remain arbitrary in
\(L^2(M_h)\times L^2(D_h)\). Their discrepancy relative to the
reconstructed reduced state is
\begin{equation}
E_{h,0}
=\|c_{f,0}^h-U_{h,0}\|_{L^2(D_h)}^2
+K^{-1}\|c_{m,0}^h-p_{h,0}\|_{L^2(M_h)}^2.
\label{eq:initial-discrepancy}
\end{equation}
Exact preparation means \(E_{h,0}=0\), equivalently
\(c_{f,0}^h=U_{h,0}\) and \(c_{m,0}^h=p_{h,0}\).
It concerns the resolved initial pair relative to the chosen reduced
initial state. It neither requires \(Q_{h,0}=0\) nor imposes the
additional Robin compatibility condition
in~\eqref{eq:reduced-initial}.
For example, \(U_{h,0}=b(0)\Psi|_{D_h}\) satisfies the stronger
conditions and has \(Q_{h,0}=0\) and \(p_{h,0}=A(0)\).
The zero reduced initial state is admitted by Assumption~\ref{ass:reduced-initial}
even when \(A(0)\ne0\), in which case it fails the stronger Robin
compatibility condition.

Put \(e_h=c_f^h-U_h\) and \(w_h=c_m^h-p_h\), and define
\begin{align}
\mathcal E_h(t)
&=\|e_h(t)\|_{L^2(D_h)}^2
+K^{-1}\|w_h(t)\|_{L^2(M_h)}^2,
\label{eq:comparison-energy}\\
\mathcal D_h(t)
&=D_f\|\nabla e_h(t)\|_{L^2(D_h)}^2
+\frac{D_m(t)}K\|\nabla w_h(t)\|_{L^2(M_h)}^2.
\label{eq:comparison-dissipation}
\end{align}
Thus \(\mathcal E_h(0)=E_{h,0}\).

For \(u=c_f^h\) or \(u=U_h\), define cumulative exterior influx by
\begin{equation}
\begin{aligned}
M[u](t)
={}&(u(t)-u(0),\Psi)_{D_h}
+D_f\int_0^t(\nabla u(s),\nabla\Psi)_{D_h}\,\mathrm ds\\
&-\int_0^t(f(s),\Psi)_{D_h}\,\mathrm ds.
\end{aligned}
\label{eq:cumulative-weak}
\end{equation}
For each fixed \(h\), the solution regularity implies that
\eqref{eq:cumulative-weak} defines \(M[u]\in C([0,T])\), with
\(M[u](0)=0\). The definition is independent of the choice of a
time-independent lifting in \(H^1(D_h)\) with traces one on
\(\Gamma_h\) and zero on \(\Gamma_D\): the difference of two such
liftings belongs to \(H^1_0(D_h)\) and is an admissible test in the
exterior weak equation. For sufficiently regular solutions,
\[
M[u](t)=\int_0^t\int_{\Gamma_h}
D_f\partial_{\nu_h}u\,\mathrm dS\,\mathrm ds.
\]
Set \(M_{\mathrm{full}}^h=M[c_f^h]\) and \(M_R^h=M[U_h]\).
These quantities measure signed cumulative transfer through
\(\Gamma_h\), taken positive into the exterior. Reservoir release
through \(\Gamma\) also accounts for changes in coating storage.

\subsection{Main comparison theorem}
\label{sec:main-comparison}

\begin{theorem}[Comparison on the physical exterior domain]
\label{cmp:thm:main}
Under Assumptions~\ref{ass:geometry},~\ref{ass:coefficients-data}
 and~\ref{ass:reduced-initial}, let
\((c_m^h,c_f^h)\) be the resolved weak solution and \(U_h\) the reduced
solution, with reconstruction \(p_h\). Then the following estimates hold.

\smallskip
\noindent\textup{(i) General \(H^1\) initial states.}
\begin{equation}
\sup_{0\le t\le T}\mathcal E_h(t)
+\int_0^T\mathcal D_h(t)\,\mathrm dt
\le C_T\left(E_{h,0}+h^3\mathcal F_T^2+h^2Q_{h,0}\right).
\label{eq:comparison-general}
\end{equation}

\smallskip
\noindent\textup{(ii) Compatible \(H^2\) initial families.}
If~\eqref{eq:reduced-initial} also holds, then
\begin{equation}
\sup_{0\le t\le T}\mathcal E_h(t)
+\int_0^T\mathcal D_h(t)\,\mathrm dt
\le C_T\left(E_{h,0}+h^3\mathcal N_T^2\right).
\label{eq:comparison-main}
\end{equation}

\smallskip
For~\eqref{eq:comparison-general}, set
\begin{equation}
\delta_h=E_{h,0}^{1/2}
+h^{3/2}\mathcal F_T+hQ_{h,0}^{1/2}.
\label{eq:general-error-scale}
\end{equation}
Then
\begin{align}
\|c_f^h-U_h\|_{L^\infty(0,T;L^2(D_h))}
+\|c_f^h-U_h\|_{L^2(0,T;H^1(D_h))}
&\le C_T\delta_h,
\label{eq:comparison-exterior}\\
\|c_m^h-p_h\|_{L^2(0,T;L^2(M_h))}
&\le C_Th\delta_h,
\label{eq:comparison-coating}\\
\sup_{0\le t\le T}
|M_{\mathrm{full}}^h(t)-M_R^h(t)|
&\le C_T\delta_h.
\label{eq:comparison-cumulative}
\end{align}
Under the hypotheses of \textup{(ii)}, the same conclusions hold with
\begin{equation}
\delta_h=E_{h,0}^{1/2}+h^{3/2}\mathcal N_T.
\label{eq:strong-error-scale}
\end{equation}

The constant \(C_T\) depends only on the fixed geometry, collar and
lifting bounds, \(h_0\), \(T\), \(D_f\), \(K\), \(D_*\), \(D^*\), and
\(\|D_m'/D_m\|_{L^\infty(0,T)}\). It is independent of \(h\) and of
the initial states. The prescribed-data norms enter through
\(\mathcal F_T\). Initial-data dependence is retained explicitly
through \(E_{h,0}\) and \(Q_{h,0}\) in \textup{(i)}, and through
\(E_{h,0}\) and \(\mathcal N_T\) in \textup{(ii)}.
The estimates are uniform along the family
\(\beta_h(t)=KD_m(t)/h\).
No thickness-uniform \(H^2\) bound on the resolved concentrations
is assumed.
\end{theorem}

The proof in Section~\ref{sec:comparison-proof} first establishes the uniform reduced regularity
and reconstruction estimates used for the compatible-data comparison.
The general estimate follows by separating the prescribed-data and
homogeneous initial-state contributions, and applying regularization
and reconstruction stability to the latter. The cumulative-influx
bound follows from~\eqref{eq:cumulative-weak}.

\begin{remark}[Initial energy, preparation and scope]
\label{rem:initial-energy-preparation-scope}
The quantity \(Q_{h,0}\) concerns the reduced initial state, whereas
\(E_{h,0}\) measures the discrepancy of the resolved initial pair.
Their contributions in~\eqref{eq:comparison-general} are distinct.
In particular,
\begin{equation}
\begin{aligned}
h^2Q_{h,0}
={}&D_fh^2\|\nabla(U_{h,0}-b(0)\Psi)\|_{L^2(D_h)}^2\\
&+KD_m(0)h\|U_{h,0}|_{\Gamma_h}-b(0)\|_{L^2(\Gamma_h)}^2.
\end{aligned}
\label{eq:initial-energy-expanded}
\end{equation}
Uniform \(H^1(D_h)\) bounds on the reduced initial family imply
\(Q_{h,0}=O(h^{-1})\), but do not ensure \(Q_{h,0}=O(1)\).
For such a family, the gradient contribution to \(Q_{h,0}\) is
uniformly bounded. Since \(\beta_h(0)\asymp h^{-1}\), a uniform
bound on \(Q_{h,0}\) is then equivalent to
\[
 \|U_{h,0}|_{\Gamma_h}-b(0)\|_{L^2(\Gamma_h)}
 =O(h^{1/2}).
\]
This controls the initial boundary-value mismatch without imposing
a Robin condition on the initial normal derivative.

For bounded prescribed-data norms and exactly prepared resolved initial
data, the resulting upper bounds are
\[
\begin{array}{lcc}
\text{Reduced initial family}
&\text{Exterior and influx}
&\text{Physical coating }L^2\\[2pt]
\sup_h\|U_{h,0}\|_{H^1(D_h)}<\infty
&O(h^{1/2})&O(h^{3/2})\\
\sup_hQ_{h,0}<\infty
&O(h)&O(h^2)\\
\text{Compatible, uniformly bounded }H^2
&O(h^{3/2})&O(h^{5/2})
\end{array}
\]
Here the exterior norms and cumulative-influx norm are those
in~\eqref{eq:comparison-exterior}
and~\eqref{eq:comparison-cumulative}; the coating norm is
\(L^2(0,T;L^2(M_h))\).
Exact preparation is not necessary: these rates also hold if
\(E_{h,0}=O(h)\), \(O(h^2)\), or \(O(h^3)\), respectively.
More generally, with bounded prescribed data, the general estimate
gives convergence whenever \(E_{h,0}\to0\) and \(h^2Q_{h,0}\to0\).

The coating norm uses physical volume. If
\(\widehat w_h(s,y,t)=w_h(\Phi(s,hy),t)\), \(0<y<1\), the collar
bounds give
\[
c h^{1/2}\|\widehat w_h\|_{L^2((0,T)\times\Gamma\times(0,1))}
\le\|w_h\|_{L^2(0,T;L^2(M_h))}
\le C h^{1/2}\|\widehat w_h\|_{L^2((0,T)\times\Gamma\times(0,1))}.
\]
Thus the compatible-data physical \(h^{5/2}\) rate corresponds to
\(h^2\) after thickness normalization.

All estimates concern fixed finite time intervals. Initial discrepancies
remain explicit; no separate initial-layer decay law, instantaneous-flux
error estimate, rate optimality, or general transient comparison with a
Dirichlet approximation is asserted.
\end{remark}


\section{Proof of the comparison theorem}
\label{sec:comparison-proof}

We first establish parameter-uniform elliptic and form-energy estimates.
We then prove the compatible-data comparison, the homogeneous rough-initial-data
comparison, and combine the source and initial-state contributions.
Throughout, the geometry and coefficients satisfy
Assumptions~\ref{ass:geometry} and~\ref{ass:coefficients-data};
the initial state and the forcing in each auxiliary problem are
specified below. Constants have the dependencies stated in
Theorem~\ref{cmp:thm:main}. We write \(\|\cdot\|_{2,G}\) for the
\(L^2(G)\) norm and \(L^2_tX=L^2(0,T;X)\). In the reduced estimates below,
\(L^p_tH^k_x=L^p(0,T;H^k(D_h))\), with \(H^0=L^2\),
and an unqualified \(\|\cdot\|_2\) denotes the \(L^2(D_h)\) norm.
For an exterior/coating pair \((X,Y)\), set
\begin{align}
 \mathfrak B_h(X,Y)
 ={}&\sup_{0\le t\le T}
 \left(\|X(t)\|_{L^2(D_h)}^2+K^{-1}\|Y(t)\|_{L^2(M_h)}^2\right)
 \notag\\
 &+\int_0^T\left(D_f\|\nabla X\|_{L^2(D_h)}^2
 +\frac{D_m(t)}K\|\nabla Y\|_{L^2(M_h)}^2\right)\,dt.
 \label{eq:s4-pair-energy}
\end{align}
Thus \(\mathfrak B_h(e_h,w_h)=\sup_t\mathcal E_h(t)+
\int_0^T\mathcal D_h(t)\,dt\).
For pairs with finite energy, the squared triangle inequality gives
\[
 \mathfrak B_h(X_1+X_2,Y_1+Y_2)
 \le 2\mathfrak B_h(X_1,Y_1)+2\mathfrak B_h(X_2,Y_2).
\]
This inequality will be used when decomposing the comparison error.

\subsection{Uniform elliptic and lower-order energy estimates}
The elliptic estimates below are uniform in both the domain parameter
$h$ and the spatially constant Robin parameter $\beta\ge0$.
Their weighted boundary terms are essential for the reconstruction
stability and the spatial-flux estimates used in the rough-initial-data
comparison. Appendix~\ref{app:uniform-robin} gives the detailed proof,
using uniform boundary charts and tangential difference quotients
that retain the Robin weight throughout.
\begin{lemma}[Uniform elliptic Robin estimates]
\label{lem:s4-elliptic}
Under Assumption~\ref{ass:geometry}, fix $D_f>0$ and let $\beta\ge0$ be spatially constant.
For $F\in L^2(D_h)$, the weak solution of
\[
 -D_f\Delta z=F\text{ in }D_h,\qquad
 D_f\partial_{\nu_h}z+\beta z=0\text{ on }\Gamma_h,\qquad
 z=0\text{ on }\Gamma_D
\]
satisfies
\begin{align}
 \|z\|_{H^2(D_h)}^2
 +\beta\|z|_{\Gamma_h}\|_{H^1(\Gamma_h)}^2
 &\le C\|F\|_{L^2(D_h)}^2,
 \label{eq:s4-H2}\\
 \|z\|_{H^3(D_h)}^2
 +\beta\|z|_{\Gamma_h}\|_{H^2(\Gamma_h)}^2
 &\le C\|F\|_{H^1(D_h)}^2.
 \label{eq:s4-H3}
\end{align}
The second estimate assumes $F\in H^1(D_h)$. The constant depends only
on $D_f$, the fixed geometry, the collar bounds and $h_0$; it is independent
of $h$, $\beta$ and $F$. The Dirichlet and Robin boundaries are disjoint
closed boundary components, as in Assumption~\ref{ass:geometry}.
\end{lemma}

The uniform charts used in Appendix~\ref{app:uniform-robin} and the Sobolev trace theorem give
\begin{align}
 \|\partial_{\nu_h}z\|_{H^{1/2}(\Gamma_h)}
 &\le C\|z\|_{H^2(D_h)},\label{eq:s4-low-normal-trace}\\
 \|\partial_{\nu_h}z\|_{H^{3/2}(\Gamma_h)}
 &\le C\|z\|_{H^3(D_h)},\label{eq:s4-normal-trace}\\
 \|g\circ\Phi(\cdot,h)\|_{H^s(\Gamma)}
 &\le C\|g\|_{H^s(\Gamma_h)},\qquad 0\le s\le\tfrac32.
 \label{eq:s4-surface-pullback}
\end{align}

Let \(\mathcal A_{h,0}\) be the positive self-adjoint operator in
\(L^2(D_h)\) associated with \(\mathfrak r_h(0)\). Lemma~\ref{lem:s4-elliptic}
and the weak Green identity identify its domain as
\[
D(\mathcal A_{h,0})=
\{v\in H^2(D_h)\cap V_h:
D_f\partial_{\nu_h}v+\beta_h(0)v=0\text{ on }\Gamma_h\}.
\]
Its form domain is \(V_h\). Compactness of \(V_h\hookrightarrow L^2(D_h)\)
gives an orthonormal eigenbasis, used below with a basis fixed in time.

\begin{lemma}[Lower-order form energy]\label{lem:s4-low}
Let \(v_t-D_f\Delta v=G\), with \(v|_{\Gamma_D}=0\),
\(D_f\partial_{\nu_h}v+\beta_hv=0\), and \(v(0)=v_0\in V_h\).
If \(G\in L^2(0,T;L^2(D_h))\), then
\begin{align}
\sup_t\mathfrak r_h(t;v,v)+\int_0^T\left\|v_t\right\|_{L^2(D_h)}^2\dd t
&\le C_T\left(\mathfrak r_h(0;v_0,v_0)+\left\|G\right\|_{L^2_tL^2_x}^2\right),\label{eq:s4-low}\\
\int_0^T\left(\left\|v\right\|_{H^2(D_h)}^2+
\beta_h\left\|v|_{\Gamma_h}\right\|_{H^1(\Gamma_h)}^2\right)\dd t
&\le C_T\left(\mathfrak r_h(0;v_0,v_0)+\left\|G\right\|_{L^2_tL^2_x}^2\right).\label{eq:s4-low-elliptic}
\end{align}
For fixed $h$, $v\in C([0,T];H^1(D_h))$.
The standard $L^2$ energy estimate controls $\sup_t\|v(t)\|_2^2+\int_0^T\mathfrak r_h(t;v,v)\dd t$ by
$C_T(\|v_0\|_{L^2(D_h)}^2+\|G\|_{L^2_tL^2_x}^2)$.
\end{lemma}
\begin{proof}
Fix $h$ and let $P_N$ be the $L^2(D_h)$ projection onto the first $N$
eigenfunctions of $\mathcal A_{h,0}$. This basis is fixed in time.
The spectral representation gives
\[
 \|P_Nv_0\|_2\le\|v_0\|_2,\qquad
 \mathfrak r_h(0;P_Nv_0,P_Nv_0)
 \le\mathfrak r_h(0;v_0,v_0).
\]
For the Galerkin solution $v_N$, the test $v_{N,t}$ is admissible.
The Lipschitz continuity of $\beta_h$ gives, almost everywhere,
\[
 \|v_{N,t}\|_2^2+
 \tfrac12\frac\dd{\dd t}\mathfrak r_h(t;v_N,v_N)
 =(G,v_{N,t})+\tfrac12\beta_h'\|v_N\|_{2,\Gamma_h}^2.
\]
Since $|\beta_h'|\le M_D\beta_h$, Young's inequality yields
\[
 \frac\dd{\dd t}\mathfrak r_h(t;v_N,v_N)+\|v_{N,t}\|_2^2
 \le\|G\|_2^2+M_D\mathfrak r_h(t;v_N,v_N).
\]
Gronwall and the initial contraction prove \eqref{eq:s4-low} uniformly
in $N$ and $h$. Testing instead by $v_N$ gives
\[
 \frac12\frac\dd{\dd t}\|v_N\|_2^2
 +\mathfrak r_h(t;v_N,v_N)=(G,v_N).
\]
Uniform Poincar\'e and Young inequalities prove the stated $L^2$ energy bound.

For fixed $h$, the usual weak compactness argument passes to the
variational equation. The bounds on $v_{N,t}$ identify its weak limit
with $v_t$ in $L^2(0,T;L^2(D_h))$, and the projected initial data converge
to $v_0$ in the form norm. Uniqueness identifies this limit with the
reduced weak solution. The energy estimates pass by weak lower
semicontinuity. In particular, for almost every $t$ the limit satisfies
\[
 D_f(\nabla v(t),\nabla\phi)_{D_h}
 +\beta_h(t)(v(t),\phi)_{\Gamma_h}
 =(G(t)-v_t(t),\phi)_{D_h},\qquad\phi\in V_h.
\]
Apply \eqref{eq:s4-H2} to this weak elliptic equation, and integrate in
time, to obtain \eqref{eq:s4-low-elliptic}. The elliptic estimate is
applied to the limit solution, not to a projected elliptic equation.
Thus
\[
 v\in H^1(0,T;L^2(D_h))\cap L^2(0,T;H^2(D_h)).
\]
The Hilbert-space time-trace embedding gives $v\in C([0,T];H^1(D_h))$.
Its initial value is $v_0$ by $L^2$ continuity. This continuity statement
is used at fixed $h$; the bounds uniform in $h$ are precisely
\eqref{eq:s4-low}--\eqref{eq:s4-low-elliptic} and the $L^2$ energy bound.
\end{proof}

\subsection{Regular reference solutions and compatible-data flux}
\begin{proposition}[Regular reference estimates]\label{prop:s4-regularity}
For the homogeneous Robin problem \(v_t-D_f\Delta v=G\), with \(v|_{\Gamma_D}=0\), let $v_0\in D(\mathcal A_{h,0})$ and $G\in H^1_tL^2_x\cap L^2_tH^1_x$. Put
\[
\mathcal H_h^2=\|v_0\|_{L^2(D_h)}^2+\|\mathcal A_{h,0}v_0\|_2^2+
\|G\|_{H^1_tL^2_x}^2+\|G\|_{L^2_tH^1_x}^2.
\]
For $z=v_t$,
\begin{align}
&\|z\|_{L^\infty_tL^2_x}^2+\|z\|_{L^2_tH^1_x}^2+\|v\|_{L^2(0,T;H^3(D_h))}^2\notag\\
&\qquad+\int_0^T\beta_h\bigl(\|v\|_{2,\Gamma_h}^2+\|z\|_{2,\Gamma_h}^2\bigr)\dd t
\le C_T\mathcal H_h^2.\label{eq:s4-time}
\end{align}
The flux $J=D_f\partial_{\nu_h}v=-\beta_h v|_{\Gamma_h}$ obeys
\begin{equation}\label{eq:s4-graph-flux}
\|J\|_{L^2_tH^{3/2}(\Gamma_h)}^2+h\|J_t\|_{L^2_tL^2(\Gamma_h)}^2
\le C_T\mathcal H_h^2.
\end{equation}
For $G=0$, specifically,
\begin{equation}\label{eq:s4-homogeneous-time}
h\|J_t\|_{L^2_tL^2(\Gamma_h)}^2
\le C_T\left(\|\mathcal A_{h,0}v_0\|_2^2+\|v_0\|_{L^2(D_h)}^2\right).
\end{equation}
\end{proposition}
\begin{proof}
Use the fixed initial-operator basis from Lemma~\ref{lem:s4-low} and
initialize $v_N$ by $P_Nv_0$. First note that initial compatibility gives
\[
 \mathfrak r_h(0;v_0,v_0)=(\mathcal A_{h,0}v_0,v_0)_{D_h}
 \le\tfrac12\bigl(\|\mathcal A_{h,0}v_0\|_2^2+\|v_0\|_2^2\bigr).
\]
Consequently the lower-order energy bounds are controlled by
$C_T\mathcal H_h^2$ without estimating the initial boundary term by
an unweighted trace inequality.

For each finite $N$, the coefficient matrix is Lipschitz in time and
$G\in H^1_tL^2_x$. Its Galerkin solution can therefore be differentiated
once in weak time derivatives. With $z_N=v_{N,t}$ this gives
\[
 (z_{N,t},\phi)+\mathfrak r_h(t;z_N,\phi)
 =(G_t,\phi)-\beta_h'(v_N,\phi)_{\Gamma_h}.
\]
At the initial time, diagonalization of the initial form gives
\begin{equation}
 z_N(0)=P_N\bigl(G(0)-\mathcal A_{h,0}v_0\bigr).
 \label{eq:s4-initial-derivative}
\end{equation}
Both terms are projected. The time-trace inequality for the
Hilbert-valued function $G$ bounds $\|G(0)\|_2$ by
$C_T\|G\|_{H^1_tL^2_x}$, with a constant independent of $h$ and $N$.

Testing by $z_N$, use the weighted estimate
\[
 |\beta_h'(v_N,z_N)_{\Gamma_h}|
 \le\tfrac12\beta_h\|z_N\|_{2,\Gamma_h}^2
   +\tfrac12M_D^2\beta_h\|v_N\|_{2,\Gamma_h}^2.
\]
Uniform Poincar\'e handles $(G_t,z_N)$. After absorption there are constants
$c,C>0$, independent of $h,N$, such that
\[
 \frac\dd{\dd t}\|z_N\|_2^2+c\mathfrak r_h(t;z_N,z_N)
 \le C\|G_t\|_2^2+C M_D^2\beta_h\|v_N\|_{2,\Gamma_h}^2.
\]
The undifferentiated $L^2$ energy bounds the last term after integration.
Together with \eqref{eq:s4-initial-derivative}, this controls
$\sup_t\|z_N\|_2^2+\int_0^T\mathfrak r_h(t;z_N,z_N)\,dt$
by $C_T\mathcal H_h^2$.

For the limit passage, fix $h$ and equip $V_h$ with the initial
form norm. The spectral projections satisfy
$\mathfrak r_h(0;P_N\phi,P_N\phi)\le
\mathfrak r_h(0;\phi,\phi)$ and are therefore bounded on $V_h$
with a constant independent of $N$ at this fixed $h$.
For arbitrary $\phi\in V_h$, use $P_N\phi$ in the differentiated
Galerkin equation and note that
$(z_{N,t},\phi)=(z_{N,t},P_N\phi)$. The trace inequality gives
\[
 \|z_{N,t}\|_{V_h'}
 \le C_h\bigl(\|z_N\|_{V_h}+\|G_t\|_2+\|v_N\|_{V_h}\bigr)
 \quad\text{for a.e. }t,
\]
where $C_h$ is independent of $N$.
Consequently $z_N$ is bounded in
$L^2(0,T;V_h)\cap H^1(0,T;V_h')$ at fixed $h$.
Passing to the limit in the original and differentiated variational
equations identifies $z=v_t$. Their initial traces are identified by
\eqref{eq:s4-initial-derivative} and
$P_N(G(0)-\mathcal A_{h,0}v_0)\to G(0)-\mathcal A_{h,0}v_0$
in $L^2(D_h)$. Thus $z(0)=G(0)-\mathcal A_{h,0}v_0$.
These auxiliary dual bounds may depend on $h$; the displayed energy
bounds are uniform in $h$ and $N$.
In particular $v\in H^1(0,T;H^1(D_h))$ and
$v_t\in L^\infty(0,T;L^2(D_h))$. No common operator domain in time, or
initial Robin condition for $v_t$, is required.

For almost every time, $-D_f\Delta v=G-v_t$ with homogeneous Robin
data. Since $G-v_t\in L^2(0,T;H^1(D_h))$, \eqref{eq:s4-H3} gives
$v\in L^2(0,T;H^3(D_h))$ and proves \eqref{eq:s4-time}. Consequently,
\begin{equation}
 \|v\|_{H^1(0,T;H^1(D_h))}
 +\|v\|_{L^2(0,T;H^3(D_h))}
 +\|v_t\|_{L^\infty(0,T;L^2(D_h))}
 \le C_T\mathcal H_h.
 \label{eq:s4-regularity}
\end{equation}
The uniform $H^3$ normal trace bounds $J$ in $L^2_tH^{3/2}(\Gamma_h)$.

For fixed $h$, the trace of $v$ is in $H^1(0,T;L^2(\Gamma_h))$.
The weak product rule thus gives
$J_t=-\beta_h'v|_{\Gamma_h}-\beta_hv_t|_{\Gamma_h}$.
Using $h\beta_h\le KD^*$ and relative variation,
\[
 h\|J_t\|_{L^2_tL^2(\Gamma_h)}^2
 \le C\int_0^T\beta_h
 \left(M_D^2\|v\|_{2,\Gamma_h}^2+\|v_t\|_{2,\Gamma_h}^2\right)\,dt.
\]
This proves \eqref{eq:s4-graph-flux}. For $G=0$, the differentiated
energy starts from $-\mathcal A_{h,0}v_0$ and its only forcing is
controlled by the undifferentiated boundary energy. This proves
\eqref{eq:s4-homogeneous-time}. Only first weak time derivatives of
$\beta_h$ and $D_m$ occur throughout.
\end{proof}

\begin{proposition}[Data-derived reduced-flux estimates]
\label{prop:s4-flux}
Under the compatible-data hypotheses
\eqref{eq:reduced-initial}, the reduced flux satisfies
\begin{align}
 \|J_h\|_{L^2(0,T;H^{3/2}(\Gamma_h))}
 +\sqrt h\,\|\partial_tJ_h\|_{L^2(0,T;L^2(\Gamma_h))}
 &\le C_T\mathcal N_T,
 \label{eq:s4-physical-flux}\\
 \|\widehat J_h\|_{L^2(0,T;H^1(\Gamma))}
 +\sqrt h\,\|\partial_t\widehat J_h\|_{L^2(0,T;L^2(\Gamma))}
 &\le C_T\mathcal N_T.
 \label{eq:s4-flux}
\end{align}
\end{proposition}
\begin{proof}
For \(v_h=U_h-b\Psi\), the source \(G_h\) in
\eqref{eq:reduced-lifted-source} satisfies
\begin{equation}
 \|G_h\|_{H^1(0,T;L^2(D_h))}
 +\|G_h\|_{L^2(0,T;H^1(D_h))}
 \le C_T\mathcal F_T.
 \label{eq:s4-source}
\end{equation}
Indeed, in weak derivatives,
\[
 \partial_tG_h=f_t-b''\Psi+D_fb'\Delta\Psi,\qquad
 \nabla G_h=\nabla f-b'\nabla\Psi+D_fb\nabla\Delta\Psi.
\]
The lifting is fixed and smooth, and restriction from $\Omega$ to $D_h$
does not enlarge these norms. In particular, no derivative of $D_m$ enters
the lifted source.
The initial compatibility gives \(v_{h,0}\in D(\mathcal A_{h,0})\), with
\(\mathcal A_{h,0}v_{h,0}=-D_f\Delta(U_{h,0}-b(0)\Psi)\).
Thus its graph norm and the source norms in
Proposition~\ref{prop:s4-regularity} are bounded by \(C_T\mathcal N_T\).
Since \(\Psi=1\) near \(\Gamma_h\),
\(J_h=D_f\partial_{\nu_h}v_h=-\beta_hv_h|_{\Gamma_h}\).
The graph-norm flux estimate and the uniform boundary pullback
\eqref{eq:s4-surface-pullback} prove both conclusions.
\end{proof}

\subsection{Reconstruction defects and compatible-data comparison}
\begin{lemma}[Residual and conditional comparison]\label{lem:s4-defects}
Let $U_h$ be a reduced reference solution with $U_{h,0}\in V_h$.
Suppose $\widehat J_h\in L^2_tH^1(\Gamma)$ and
$\partial_t\widehat J_h\in L^2_tL^2(\Gamma)$.
Here $\nabla_{\rm tan}$ denotes the gradient tangent to the parallel
surface $\Gamma_r$ at $x=\Phi(s,r)$.
Let
\begin{equation}
F_h=A'-\frac r{D_m}\partial_t\widehat J_h+
\frac{rD_m'}{D_m^2}\widehat J_h+H\widehat J_h
=p_{h,t}-D_mH\partial_rp_h.
\label{eq:s4-residual}
\end{equation}
Then
\begin{align}
\|F_h\|_{L^2_tL^2(M_h)}^2
&\le C\left[h\|A'\|_{L^2_t}^2+h^3\|\partial_t\widehat J_h\|_{L^2_tL^2_\Gamma}^2\right.\notag\\
&\hspace{18mm}\left.+(h+h^3M_D^2)\|\widehat J_h\|_{L^2_tL^2_\Gamma}^2\right],\label{eq:s4-defect-normal}\\
\|\nabla_{\rm tan}p_h\|_{L^2_tL^2(M_h)}^2
&\le Ch^3\|\widehat J_h\|_{L^2_tH^1(\Gamma)}^2.\label{eq:s4-defect-tangential}
\end{align}
For any resolved $L^2$ initial pair,
\begin{align}
\mathfrak B_h(e_h,w_h)\le C_T\bigl[&
E_{h,0}+h^3\|A'\|_{L^2_t}^2+
h^3\|\widehat J_h\|_{L^2_tH^1(\Gamma)}^2\notag\\
&+h^5\|\partial_t\widehat J_h\|_{L^2_tL^2(\Gamma)}^2\bigr].\label{eq:s4-conditional}
\end{align}
\end{lemma}
\begin{proof}
Differentiating the reconstruction gives the expression for $F_h$,
using $\partial_rp_h=-\widehat J_h/D_m$ and
$\partial_{rr}p_h=0$. Its tangential gradient is
\[
 (\nabla_{\rm tan}p_h)(\Phi(s,r),t)
 =-\frac{r}{D_m(t)}(I+rS(s))^{-T}
       \nabla_\Gamma\widehat J_h(s,t),
\]
where the inverse transpose acts on the tangent space.
Integrating $1$ and $r^2$ over $0<r<h$, using the uniform Jacobian
and metric bounds and
$|D_m'/D_m^2|\le M_D/D_*$, proves
\eqref{eq:s4-defect-normal}--\eqref{eq:s4-defect-tangential}.

Retain the partition weights:
\[
q^h=\begin{cases}c_m^h/K&\text{in } M_h,\\c_f^h&\text{in } D_h,\end{cases}
\quad
P_h=\begin{cases}p_h/K&\text{in } M_h,\\U_h&\text{in } D_h,\end{cases}
\quad Z_h=q^h-P_h.
\]
The pieces of $P_h$ match at $\Gamma_h$; $p_h=A$ on $\Gamma$, $p_h=KU_h$ on $\Gamma_h$, and $-D_m\partial_rp_h=J_h$.
Let $\phi\in V_0$. Integration of the normal diffusion term uses
$\partial_r\mathfrak j=H\mathfrak j$ and $\phi|_\Gamma=0$, giving
\[
 \begin{aligned}
 &\int_{M_h}p_{h,t}\phi
   +D_m\int_{M_h}\nabla p_h\cdot\nabla\phi\\
 &\qquad=\int_{M_h}F_h\phi
   +D_m\int_{M_h}\nabla_{\rm tan}p_h\cdot\nabla_{\rm tan}\phi
   -\int_{\Gamma_h}J_h\phi.
 \end{aligned}
\]
The restriction $\phi|_{D_h}$ belongs to $V_h$, so the reduced weak
equation gives
\[
 \begin{aligned}
 &\langle\partial_tU_h,\phi|_{D_h}\rangle_{V_h',V_h}
   +D_f\int_{D_h}\nabla U_h\cdot\nabla\phi\\
 &\qquad=\int_{D_h}f\phi+\int_{\Gamma_h}J_h\phi.
 \end{aligned}
\]
Both interface integrals use the same physical surface measure and
cancel exactly.

With mass weight $\rho_h=K$ in $ M_h$, $1$ outside, and diffusion weight $a_h=KD_m$ in $ M_h$, $D_f$ outside, subtraction gives
\begin{align*}
\langle\partial_t(\mathcal M_hZ_h),\phi\rangle_{V_0^\prime,V_0}+\int_\Omega a_h\nabla Z_h\cdot\nabla\phi
&=-\int_{ M_h}F_h\phi\\
&\quad-D_m\int_{ M_h}\nabla_{\rm tan}p_h\cdot\nabla_{\rm tan}\phi.
\end{align*}
Here \(\mathcal M_h\) is the weighted Hilbert-space embedding defined in Section~\ref{sec:micro}.
For fixed $h$, the assumed flux regularity gives
$p_h\in H^1_tL^2(M_h)\cap L^2_tH^1(M_h)$.
The matching traces give $Z_h\in L^2(0,T;V_0)$. The displayed weak
equation is first understood in the distributional sense in time.
Its right-hand side belongs to $L^2(0,T;V_0')$, and the diffusion
form is bounded on $V_0$. It follows that
$\partial_t(\mathcal M_hZ_h)\in L^2(0,T;V_0')$.
Thus $Z_h\in C([0,T];H_h)$, and the continuous initial values of
the resolved and reconstructed fields give
$\|Z_h(0)\|_{H_h}^2=E_{h,0}$.
The time-independent weighted embedding supplies the Hilbert-triple
energy identity \cite{LionsMagenes1972}, justifying the test by
\(Z_h\) and giving
\[
\tfrac12\mathcal E_h'+\mathcal D_h
=-K^{-1}(F_h,w_h)_{ M_h}
-\frac{D_m}K(\nabla_{\rm tan}p_h,\nabla_{\rm tan}w_h)_{ M_h}.
\]
Since \(w_h|_\Gamma=0\), the coating Poincar\'e inequality
\eqref{eq:thin-poincare} gives
\[
 \|w_h\|_{2,M_h}\le Ch\|\nabla w_h\|_{2,M_h}.
\]
Young's inequality implies
\[
\mathcal E_h'+c\mathcal D_h\le C\left(h^2\|F_h\|_{2, M_h}^2+
\|\nabla_{\rm tan}p_h\|_{2, M_h}^2\right).
\]
Before combining the flux norms, this proves the useful bound
\[
 \mathfrak B_h(e_h,w_h)\le C\left(E_{h,0}
 +h^2\|F_h\|_{L^2_tL^2(M_h)}^2
 +\|\nabla_{\rm tan}p_h\|_{L^2_tL^2(M_h)}^2\right).
\]
Applying \eqref{eq:s4-defect-normal}--\eqref{eq:s4-defect-tangential}
then gives \eqref{eq:s4-conditional}; the $h^5M_D^2$ term is bounded
by $h_0^2M_D^2$ times the $h^3$ spatial-flux contribution.
The uncombined bound will also be used for the regularized initial state.
This energy test is used only for regular reference reconstructions, not directly for the rough reconstruction.
\end{proof}

\begin{proposition}[Compatible-data comparison]
\label{prop:s4-compatible}
For each fixed \(h\), suppose \(U_{h,0}\in H^2(D_h)\cap V_h\)
satisfies the initial Robin condition in \eqref{eq:reduced-initial}.
Then
\begin{equation}
 \mathfrak B_h(e_h,w_h)
 \le C_T\left[E_{h,0}
 +h^3\left(\mathcal F_T^2+\|U_{h,0}\|_{H^2(D_h)}^2\right)\right].
 \label{eq:s4-compatible-comparison}
\end{equation}
For \(U_{h,0}=b(0)\Psi|_{D_h}\) and exactly prepared resolved initial data,
\(\mathfrak B_h(e_h,w_h)\le C_Th^3\mathcal F_T^2\).
\end{proposition}
\begin{proof}
The lifted initial state lies in \(D(\mathcal A_{h,0})\).
Its graph norm and the lifted source norms are bounded by
\(C_T(\mathcal F_T+\|U_{h,0}\|_{H^2(D_h)})\).
Proposition~\ref{prop:s4-regularity} and the uniform pullback give
\[
 \|\widehat J_h\|_{L^2_tH^1(\Gamma)}^2+
 h\|\partial_t\widehat J_h\|_{L^2_tL^2(\Gamma)}^2
 \le C_T\left(\mathcal F_T^2+\|U_{h,0}\|_{H^2(D_h)}^2\right).
\]
Apply \eqref{eq:s4-conditional}, using \(h^4\le h_0h^3\).
If \(U_{h,0}=b(0)\Psi\), the lifted initial state is zero and the
prepared exterior and coating initial states are \(b(0)\Psi\) and
\(A(0)\). Their discrepancy vanishes, and the lifting norm is controlled
by \(\mathcal F_T\). This proves the last assertion.
\end{proof}

\subsection{General initial states: stability and regularization}
\begin{lemma}[Reconstructed homogeneous-pair stability]\label{lem:s4-stability}
Let $d_t-D_f\Delta d=0$ with homogeneous outer Dirichlet and Robin data, $d_0\in V_h$. Define
\[
(\mathcal P_h d)(\Phi(s,r),t)=Kr\,d(\Phi(s,h),t)/h.
\]
Then
\begin{equation}\label{eq:s4-stability}
\mathfrak B_h(d,\mathcal P_h d)\le C_T\left(\|d_0\|_{L^2(D_h)}^2+
h^2\mathfrak r_h(0;d_0,d_0)\right).
\end{equation}
\end{lemma}
\begin{proof}
Put $S_0=\|d_0\|_2^2$, $Q_0=\mathfrak r_h(0;d_0,d_0)$.
The homogeneous $L^2$ energy and Lemma~\ref{lem:s4-low} give
\[
\sup_t\|d\|_2^2+\int_0^T\mathfrak r_h(t;d,d)\dd t\le CS_0,\quad
\sup_t\mathfrak r_h(t;d,d)+\int_0^T\|d_t\|_2^2\dd t\le C_TQ_0.
\]
Apply \eqref{eq:s4-H2} with $F=-d_t$ to obtain
$\int_0^T\beta_h\|d|_{\Gamma_h}\|_{H^1(\Gamma_h)}^2\dd t\le C_TQ_0$.
Normal-coordinate integration gives
\begin{align*}
\|\mathcal P_h d\|_{2, M_h}^2&\le Ch\|d\|_{2,\Gamma_h}^2,\\
\|\partial_r\mathcal P_h d\|_{2, M_h}^2&\le Ch^{-1}\|d\|_{2,\Gamma_h}^2,\\
\|\nabla_{\rm tan}\mathcal P_h d\|_{2, M_h}^2&\le Ch\|d|_{\Gamma_h}\|_{H^1(\Gamma_h)}^2.
\end{align*}
The relevant conversions of the boundary weight are
\[
 \frac h{\beta_h(t)}\le Ch^2,\qquad
 \frac1{h\beta_h(t)}\le C.
\]
Thus the first reconstruction bound has time supremum at most
$C_Th^2Q_0$. The integrated normal derivative is bounded by
$C\int_0^T\beta_h\|d\|_{2,\Gamma_h}^2\,dt\le CS_0$,
and the integrated tangential derivative is bounded by $C_Th^2Q_0$.
Together with exterior energy these prove \eqref{eq:s4-stability}, including the physical $K$ weights.
For fixed $h$, Lemma~\ref{lem:s4-low} supplies continuous boundary traces and hence the natural continuous $L^2(M_h)$ initial reconstruction.
\end{proof}

\begin{lemma}[Initial Robin resolvent]\label{lem:s4-resolvent}
For $v_0\in V_h$, $\varepsilon>0$, set
\[
v_0^\varepsilon=(I+\varepsilon\mathcal A_{h,0})^{-1}v_0,\quad Q=\mathfrak r_h(0;v_0,v_0).
\]
Then $v_0^\varepsilon\in D(\mathcal A_{h,0})$ and
\begin{align}
\|v_0-v_0^\varepsilon\|_2^2&\le\varepsilon Q,&
\mathfrak r_h(0;v_0-v_0^\varepsilon,v_0-v_0^\varepsilon)&\le Q,\label{eq:s4-resolvent-difference}\\
\mathfrak r_h(0;v_0^\varepsilon,v_0^\varepsilon)&\le Q,&
\|\mathcal A_{h,0}v_0^\varepsilon\|_2^2&\le Q/(4\varepsilon).\label{eq:s4-resolvent-regularized}
\end{align}
\end{lemma}
\begin{proof}
In the initial-operator eigenbasis write $v_0=\sum a_je_j$ with $\lambda_j>0$.
Then $Q=\sum\lambda_j|a_j|^2$ and
$v_0^\varepsilon=\sum(1+\varepsilon\lambda_j)^{-1}a_je_j$.
Use, term by term,
\[
\left(\frac{\varepsilon\lambda}{1+\varepsilon\lambda}\right)^2\le\varepsilon\lambda,\quad
\frac1{(1+\varepsilon\lambda)^2}\le1,\quad
\frac{\lambda^2}{(1+\varepsilon\lambda)^2}\le\frac{\lambda}{4\varepsilon}.
\]
The remaining form difference is contractive because
$\varepsilon\lambda/(1+\varepsilon\lambda)\le1$.
The last estimate implies
\(v_0^\varepsilon\in D(\mathcal A_{h,0})\)
by the spectral characterization of the operator domain.
All constants are independent of $h$. 
\end{proof}

\begin{proposition}[Homogeneous rough-initial-data comparison]\label{prop:s4-rough}
Let $A=f=0$, $v_0\in V_h$, and let $v$ be the reduced solution.
For any resolved \(L^2\) initial pair, set
\[
 E_0=\|c_{f,0}^h-v_0\|_{L^2(D_h)}^2+
 K^{-1}\|c_{m,0}^h-\mathcal P_hv_0\|_{L^2(M_h)}^2.
\]
Then, with $Q=\mathfrak r_h(0;v_0,v_0)$,
\begin{equation}\label{eq:s4-rough}
\mathfrak B_h(c_f^h-v,c_m^h-\mathcal P_h v)\le C_T(E_0+h^2Q).
\end{equation}
\end{proposition}
\begin{proof}
Let $v^\varepsilon$ start from the resolvent-regularized state. Its
initial form energy is at most $Q$. All constants in this proof are
independent of $h$ and $\varepsilon$; the dependence on the regularized
initial graph norm is retained explicitly.
Lemma~\ref{lem:s4-low} and \eqref{eq:s4-H2} give
\[
\|v^\varepsilon\|_{L^2(0,T;H^2(D_h))}^2+
\int_0^T\beta_h\|v^\varepsilon|_{\Gamma_h}\|_{H^1(\Gamma_h)}^2\dd t\le C_TQ.
\]
For $J^\varepsilon=D_f\partial_{\nu_h}v^\varepsilon=-\beta_h v^\varepsilon|_{\Gamma_h}$,
the normal trace \eqref{eq:s4-low-normal-trace} and weighted boundary estimate give, respectively,
\begin{equation}\label{eq:s4-regularized-spatial}
\|J^\varepsilon\|_{L^2_tL^2(\Gamma_h)}^2\le C_TQ,\qquad
\|J^\varepsilon\|_{L^2_tH^1(\Gamma_h)}^2\le C_Th^{-1}Q.
\end{equation}
Indeed, the normal trace estimate gives
\[
 \|J^\varepsilon\|_{L^2_tL^2(\Gamma_h)}^2
 \le C\|v^\varepsilon\|_{L^2_tH^2(D_h)}^2\le C_TQ.
\]
For the stronger boundary norm, spatial constancy of $\beta_h$ gives
\[
 \begin{aligned}
 \|J^\varepsilon\|_{L^2_tH^1(\Gamma_h)}^2
 &=\int_0^T\beta_h^2
       \|v^\varepsilon|_{\Gamma_h}\|_{H^1(\Gamma_h)}^2\,dt\\
 &\le\frac{KD^*}{h}\int_0^T\beta_h
       \|v^\varepsilon|_{\Gamma_h}\|_{H^1(\Gamma_h)}^2\,dt
 \le C_Th^{-1}Q.
 \end{aligned}
\]
Thus the first estimate uses the conormal trace, while the $H^1$
estimate uses the weighted boundary regularity.
Uniform Poincar\'e gives \(\|v_0^\varepsilon\|_2^2\le C\mathfrak r_h(0;v_0^\varepsilon,v_0^\varepsilon)\le CQ\). Thus \eqref{eq:s4-homogeneous-time} and \eqref{eq:s4-resolvent-regularized} give
\begin{equation}\label{eq:s4-regularized-time}
h\|J_t^\varepsilon\|_{L^2_tL^2(\Gamma_h)}^2\le C_T(1+\varepsilon^{-1})Q.
\end{equation}

The uniform pullback \eqref{eq:s4-surface-pullback} gives the
corresponding estimates for \(\widehat J^\varepsilon\).
Use the uncombined energy bound in the proof of
Lemma~\ref{lem:s4-defects}. For $A'=0$, each contribution is bounded as follows:
\begin{align*}
 h^2\|F_h^\varepsilon\|_{L^2_tL^2(M_h)}^2
 &\le C\left[(h^3+h^5M_D^2)
       \|\widehat J^\varepsilon\|_{L^2_tL^2_\Gamma}^2
       +h^5\|\partial_t\widehat J^\varepsilon\|_{L^2_tL^2_\Gamma}^2\right]\\
 &\le C_T(h^3+h^4+h^4/\varepsilon)Q,\\
 \|\nabla_{\rm tan}p_h^\varepsilon\|_{L^2_tL^2(M_h)}^2
 &\le Ch^3\|\widehat J^\varepsilon\|_{L^2_tH^1(\Gamma)}^2
 \le C_Th^2Q.
\end{align*}
Consequently the sum is at most $C_T(h^2+h^4/\varepsilon)Q$.
All absorptions of higher powers use only $h<h_0$.
The regularized initial discrepancy obeys
\begin{equation}\label{eq:s4-regularized-initial}
E_0^\varepsilon\le C\left(E_0+(\varepsilon+h^2)Q\right).
\end{equation}
Indeed the exterior difference is at most $\varepsilon Q$. For the coating, put $d_0=v_0-v_0^\varepsilon$:
\[
\|\mathcal P_h d_0\|_{2, M_h}^2
\le Ch\|d_0\|_{2,\Gamma_h}^2
\le Ch^2\mathfrak r_h(0;d_0,d_0)\le Ch^2Q.
\]
Consequently
\[
\mathfrak B_h(c_f^h-v^\varepsilon,c_m^h-\mathcal P_h v^\varepsilon)
\le C_T\left(E_0+(\varepsilon+h^2+h^4/\varepsilon)Q\right).
\]
Now $d=v-v^\varepsilon$ solves the homogeneous reduced equation from $d_0$.
Lemma~\ref{lem:s4-stability} and \eqref{eq:s4-resolvent-difference} give
$\mathfrak B_h(d,\mathcal P_h d)\le C_T(\varepsilon+h^2)Q$.
Add the error pairs and use the squared triangle inequality.
Choosing $\varepsilon=h^2$ balances the regularization cost
$\varepsilon Q$ with the temporal-flux cost $h^4Q/\varepsilon$;
both equal $h^2Q$. This proves \eqref{eq:s4-rough} without taking a
separate $\varepsilon\to0$ limit. The stability estimate compares the
actual rough solution with the regularized one directly.

Only the regularized reconstruction is differentiated in the energy test.
The growth of its initial graph norm is retained in
\(h^4Q/\varepsilon\); no uniform \(H^2\) bound on the regularized
initial family is used.
\end{proof}

\subsection{Completion of the comparison and observable estimates}
\begin{proof}[Proof of Theorem~\ref{cmp:thm:main}]
Taking the supremum of the initial \(H^2\) norm in Proposition~\ref{prop:s4-compatible} proves \eqref{eq:comparison-main}.
For the general estimate, let $U_h^{\rm src}$ use the given $A,f$ and initial state $b(0)\Psi$.
Let its resolved counterpart have initial exterior $b(0)\Psi$ and initial coating $A(0)$.
Their discrepancy and lifted initial state are zero, so Proposition~\ref{prop:s4-compatible} bounds their error pair by $C_Th^3\mathcal F_T^2$.

Subtract this pair from the actual solutions. By linearity and
uniqueness, the remaining reduced solution $v_h^{\rm ini}$ has zero
reservoir/source data and initial state $v_{h,0}$.
The remaining resolved pair has zero reservoir/source data and initial
states $c_{f,0}^h-b(0)\Psi$ and $c_{m,0}^h-A(0)$.
Reconstructions split exactly:
\[
U_h=U_h^{\rm src}+v_h^{\rm ini},\quad
p_h=p_h^{\rm src}+\mathcal P_h v_h^{\rm ini},\quad
p_{h,0}=A(0)+\mathcal P_h v_{h,0}.
\]
The remaining initial discrepancy is exactly $E_{h,0}$: its components are $c_{f,0}^h-U_{h,0}$ and $c_{m,0}^h-p_{h,0}$.
Apply Proposition~\ref{prop:s4-rough}, obtaining $C_T(E_{h,0}+h^2 Q_{h,0})$.
Adding error pairs proves \eqref{eq:comparison-general}.
\end{proof}

\begin{proof}[Observable estimates in Theorem~\ref{cmp:thm:main}]
The energy estimates and uniform exterior Poincar\'e give
\eqref{eq:comparison-exterior} with the error scale corresponding
to either part of the theorem.
The trace \(w_h|_\Gamma=0\) gives
$\|w_h\|_{L^2_tL^2(M_h)}\le Ch\|\nabla w_h\|_{L^2_tL^2(M_h)}$.
This proves \eqref{eq:comparison-coating}. For cumulative influx use
\[
M[u](t)=(u(t)-u(0),\Psi)_{ D_h}
+D_f\int_0^t(\nabla u,\nabla\Psi)_{ D_h}\dd s-\int_0^t(f,\Psi)_{ D_h}\dd s.
\]
Subtracting yields
\[
M_{\mathrm{full}}^h(t)-M_{\mathrm R}^h(t)
=(e_h(t)-e_h(0),\Psi)_{ D_h}
+D_f\int_0^t(\nabla e_h,\nabla\Psi)_{ D_h}\dd s.
\]
Uniform lifting bounds and Cauchy--Schwarz give
\[
 \begin{aligned}
 \sup_{0\le t\le T}|M_{\mathrm{full}}^h(t)-M_{\mathrm R}^h(t)|
 &\le C_T\bigl(\|e_h\|_{L^\infty_tL^2(D_h)}
      +\|e_h(0)\|_{L^2(D_h)}
      +\|\nabla e_h\|_{L^2_tL^2(D_h)}\bigr)\\
 &\le C_T\delta_h,
 \end{aligned}
\]
where $\delta_h$ is the error scale for the relevant part of the theorem
and $\|e_h(0)\|_{L^2(D_h)}\le E_{h,0}^{1/2}$.
This proves \eqref{eq:comparison-cumulative}. No instantaneous
conormal-flux error or initial normal trace is needed.
\end{proof}

\section{Planar comparison and finite interface transfer}
\label{sec:planar}

The results in this section use compatible \(H^2\) reduced initial
families under their own data assumptions. They complement the curved
ideal-partition comparison; the general \(H^1\) result does not extend
the finite-transfer comparison automatically.

We consider one-dimensional normal transport through a planar
coating. This setting also describes rectangular configurations
with transversely constant data, as specified below, and admits
a direct comparison without tangential-flux regularity.
Let $I=(0,L)$ be the exterior and $I_h=(-h,0)$ the coating.
Write $D(t)=D_m(t)$, $K=K_{\mathrm{out}}$, and
$A=K_{\mathrm{in}}c_{\mathrm{int}}$.
The resolved fields are $(m_h,u_h)$, and $U_h$ denotes the
reduced exterior field. The bulk equations and outer conditions are
\begin{equation}
\begin{gathered}
 \partial_tu_h-D_f\partial_{xx}u_h=f,\qquad
 \partial_tU_h-D_f\partial_{xx}U_h=f
 \quad\text{in }I\times(0,T),\\
 u_h(L,t)=U_h(L,t)=0,\qquad
 \partial_tm_h-D(t)\partial_{xx}m_h=0
 \quad\text{in }I_h\times(0,T).
\end{gathered}
\label{eq:flatmodels}
\end{equation}
Assume
\begin{equation}
 D\in W^{1,\infty}(0,T),\qquad
 0<D_*\le D\le D^*,\qquad
 A\in H^2(0,T),\qquad
 f\in H^1(0,T;L^2(I)),
 \label{eq:flatdata}
\end{equation}
and let the compatible reduced initial family satisfy
\begin{equation}
 \mathcal N_{\mathrm{fl}}^2
 =\|A\|_{H^2(0,T)}^2
  +\|f\|_{H^1(0,T;L^2(I))}^2
  +\sup_{0<h<h_0}\|U_{h,0}\|_{H^2(I)}^2
 <\infty.
 \label{eq:flatN}
\end{equation}
The initial family satisfies $U_{h,0}(L)=0$ and the compatibility
condition for the Robin law in use. The source need not belong
to $L^2(0,T;H^1(I))$ in this section.
We denote the transfer permeability by $\gamma_h$; the coefficient
multiplying the reduced concentration in the Robin condition is
$\alpha_h=K\gamma_h$.
Constants in the comparison and reduced-regularity estimates may
depend on $T,L,h_0,D_f,K$, $D_*,D^*$ and
$M_D=\|D'/D\|_{L^\infty(0,T)}$, but are independent of $h$ and
of the positive, time-independent kinetic parameters $k_i,k_o$.

\begin{lemma}[Uniform regularity of the planar Robin family]
\label{lem:flatreg}
Let
\[
 \gamma_h(t)=\frac{D(t)}h
 \quad\text{or}\quad
 \gamma_h(t)
 =\bigl(k_i^{-1}+h/D(t)+k_o^{-1}\bigr)^{-1},
\]
where $k_i,k_o>0$ are time-independent and may depend on $h$.
If the reduced field satisfies
\begin{equation}
\begin{aligned}
 -D_fU_{h,x}(0,t)
 &=\gamma_h(t)\bigl[A(t)-KU_h(0,t)\bigr],\\
 -D_fU_{h,0}'(0)
 &=\gamma_h(0)\bigl[A(0)-KU_{h,0}(0)\bigr],
\end{aligned}
\label{eq:flat-robin}
\end{equation}
then
\begin{equation}
 \|U_h\|_{H^1(0,T;H^1(I))}
 +\|U_{h,t}\|_{L^\infty(0,T;L^2(I))}
 \le C_T\mathcal N_{\mathrm{fl}}.
 \label{eq:flatreg}
\end{equation}
The constant is independent of $h,k_i,k_o$ under the uniform
data bound in \eqref{eq:flatdata}--\eqref{eq:flatN}.
\end{lemma}

\begin{proof}
Choose a fixed smooth $\psi$ equal to one near $0$ and zero
near $L$. Set
\[
 b=A/K,\qquad v_h=U_h-b\psi,\qquad
 \alpha_h=K\gamma_h.
\]
Then $v_h(L,t)=0$,
$-D_fv_{h,x}(0,t)+\alpha_h(t)v_h(0,t)=0$, and
\[
 \partial_tv_h-D_fv_{h,xx}
 =G:=f-b'\psi+D_fb\psi'',
 \qquad
 \|G\|_{H^1(0,T;L^2(I))}
 \le C_T\mathcal N_{\mathrm{fl}}.
\]
For $V=\{v\in H^1(I):v(L)=0\}$, let
\[
 r_h(t;v,\varphi)
 =D_f(v_x,\varphi_x)_I
  +\alpha_h(t)v(0)\varphi(0).
\]
In both cases,
\[
 |\alpha_h'(t)|\le M_D\alpha_h(t),
 \qquad M_D=\|D'/D\|_{L^\infty(0,T)}.
\]
Indeed, in the ideal case $\alpha_h'/\alpha_h=D'/D$.
For finite transfer, with $R_h=k_i^{-1}+h/D+k_o^{-1}$,
\[
 \frac{\alpha_h'}{\alpha_h}
 =\frac{D'}D\,\frac{h/D}{R_h},
 \qquad 0\le\frac{h/D}{R_h}\le1.
\]

For fixed parameters, use the eigenbasis of the operator
associated with $r_h(0)$ in $L^2(I)$, and project
$v_{h,0}=U_{h,0}-b(0)\psi$ onto its first $N$ modes.
Initial compatibility gives
$v_{h,0}\in D(\mathcal A_{h,0})$, with
$\mathcal A_{h,0}v_{h,0}=-D_fv_{h,0}''$.
Consequently,
\[
 \|v_{h,0}\|_{L^2(I)}
 +\|\mathcal A_{h,0}v_{h,0}\|_{L^2(I)}
 \le C_T\mathcal N_{\mathrm{fl}}.
\]
The Galerkin matrices are Lipschitz in time and
$G\in H^1(0,T;L^2(I))$, so the finite-dimensional equation
can be differentiated once in the weak sense.
The Galerkin equations and their time derivatives are
\begin{align*}
 (v_{h,N,t},\varphi)_I
 +r_h(t;v_{h,N},\varphi)
 &=(G,\varphi)_I,\\
 (z_{h,N,t},\varphi)_I
 +r_h(t;z_{h,N},\varphi)
 &=(G_t,\varphi)_I
   -\alpha_h'v_{h,N}(0,t)\varphi(0),
 \qquad z_{h,N}=v_{h,N,t}.
\end{align*}
Writing $P_N$ for the $L^2$ projection, the initial derivative is
\[
 z_{h,N}(\cdot,0)
 =P_N\bigl(f(0)+D_fU_{h,0}''-b'(0)\psi\bigr),
 \qquad
 \|z_{h,N}(\cdot,0)\|_{L^2(I)}
 \le C_T\mathcal N_{\mathrm{fl}}.
\]
Testing the first equation with $v_{h,N}$ gives uniform
$L^\infty_tL^2_x$ and $L^2_tH^1_x$ bounds, together with
a bound on
$\int_0^T\alpha_h|v_{h,N}(0,t)|^2\,dt$.
For the differentiated equation, use
\[
 |\alpha_h'v_{h,N}(0,t)z_{h,N}(0,t)|
 \le \frac12\alpha_h|z_{h,N}(0,t)|^2
     +\frac12M_D^2\alpha_h|v_{h,N}(0,t)|^2.
\]
Testing with $z_{h,N}$ and applying Poincar\'e and Young
inequalities gives uniform $L^\infty_tL^2_x$ and
$L^2_tH^1_x$ bounds for $z_{h,N}$ as well.
Passing to the limit as in
Proposition~\ref{prop:s4-regularity} and adding $b\psi$
proves the lemma.
The bulk equation also gives
$U_{h,xx}=(U_{h,t}-f)/D_f\in L^2(0,T;L^2(I))$;
thus the reduced normal flux has its usual Sobolev trace for
almost every time, without a spatial derivative of $f$.
\end{proof}

\subsection{Ideal partition}

The resolved interface conditions are
\begin{equation}
\begin{gathered}
 m_h(-h,t)=A(t),\qquad m_h(0,t)=Ku_h(0,t),\\
 -D(t)m_{h,x}(0,t)=-D_fu_{h,x}(0,t).
\end{gathered}
\label{eq:flat-partition}
\end{equation}
The reduced coefficient is $\gamma_h=D/h$. Define
\begin{equation}
 p_h(x,t)
 =A(t)+\frac{x+h}{h}\bigl[KU_h(0,t)-A(t)\bigr].
 \label{eq:flatidealprofile}
\end{equation}
This reconstruction satisfies
\[
 p_h(-h,t)=A(t),\qquad p_h(0,t)=KU_h(0,t),\qquad
 -D(t)p_{h,x}(0,t)=-D_fU_{h,x}(0,t).
\]
Its storage residual obeys
\begin{equation}
 \|p_{h,t}\|_{L^2(0,T;L^2(I_h))}^2
 \le C_T h\mathcal N_{\mathrm{fl}}^2,
 \label{eq:flatdefect}
\end{equation}
by Lemma~\ref{lem:flatreg} and the one-dimensional trace inequality.

For either exterior solution $z$, define cumulative influx using
$\zeta(x)=1-x/L$:
\begin{equation}
 M[z](t)
 =(z(t)-z(0),\zeta)_I
 +D_f\int_0^t(z_x,\zeta_x)_I\,ds
 -\int_0^t(f,\zeta)_I\,ds.
 \label{eq:flatrelease}
\end{equation}
Here $z(t)$ and $z(0)$ denote spatial functions at the indicated
times. For smooth solutions this quantity equals
\[
 M[z](t)=\int_0^t-D_fz_x(0,s)\,ds.
\]
Writing $e_h=u_h-U_h$, subtraction gives
\begin{equation}
\begin{aligned}
 M[u_h](t)-M[U_h](t)
 ={}&(e_h(\cdot,t)-e_h(\cdot,0),\zeta)_I\\
 &+D_f\int_0^t(e_{h,x},\zeta_x)_I\,ds.
\end{aligned}
\label{eq:flatreleasediff}
\end{equation}

\begin{theorem}[Planar ideal-partition comparison]
\label{thm:flat}
Under \eqref{eq:flatdata}--\eqref{eq:flatN} and the compatible
initial family in \eqref{eq:flat-robin}, set
$e_h=u_h-U_h$, $w_h=m_h-p_h$, and
\[
 E_h(t)
 =\|e_h(t)\|_{L^2(I)}^2
  +K^{-1}\|w_h(t)\|_{L^2(I_h)}^2,
\]
\[
 D_h^{\mathrm{fl}}(t)
 =D_f\|e_{h,x}(t)\|_{L^2(I)}^2
  +\frac{D(t)}K\|w_{h,x}(t)\|_{L^2(I_h)}^2.
\]
The resolved weak solution with arbitrary $L^2$ initial data
satisfies
\begin{equation}
 \sup_{0\le t\le T}E_h(t)
 +\int_0^T D_h^{\mathrm{fl}}(t)\,dt
 \le C_T\bigl[E_h(0)+h^3\mathcal N_{\mathrm{fl}}^2\bigr].
 \label{eq:flatmain}
\end{equation}
Writing
\[
 \delta_h^{\mathrm{fl}}
 =E_h(0)^{1/2}+h^{3/2}\mathcal N_{\mathrm{fl}},
\]
one obtains
\begin{align}
 &\|e_h\|_{L^\infty(0,T;L^2(I))}
  +\|e_h\|_{L^2(0,T;H^1(I))}
  +\sup_{0\le t\le T}|M[u_h](t)-M[U_h](t)|
 \le C_T\delta_h^{\mathrm{fl}},
 \label{eq:flat-ideal-outputs}\\
 &\|w_h\|_{L^2(0,T;L^2(I_h))}
 \le C_T h\delta_h^{\mathrm{fl}}.
 \label{eq:flat-ideal-coating}
\end{align}
\end{theorem}

\begin{proof}
After lifting the boundary data, weak well-posedness follows
from the coercive form with mass norm
\[
 K^{-1}\|m\|_{L^2(I_h)}^2+\|u\|_{L^2(I)}^2
\]
on the space
\[
 \bigl\{(m,u)\in H^1(I_h)\times H^1(I):
 m(-h)=0,\ u(L)=0,\ m(0)=Ku(0)\bigr\}.
\]
One admissible lifting is $(A,b\psi)$, with the fixed $\psi$
used in Lemma~\ref{lem:flatreg}.
The reconstructed pair has the same concentration and flux
matching conditions as the resolved pair. Subtraction and
the Hilbert-triple energy identity give
\[
 \frac12E_h'+D_h^{\mathrm{fl}}
 =-K^{-1}(p_{h,t},w_h)_{I_h}.
\]
After subtraction of the lifting, the reconstructed pair belongs
to the homogeneous energy space displayed above. Moreover,
$p_{h,t}\in L^2(0,T;L^2(I_h))$, while
$U_{h,t}\in L^2(0,T;L^2(I))$. Thus subtraction gives an
energy-space error with its time derivative in the weighted dual
space, which justifies this identity for weak resolved solutions.
The continuous product-$L^2$ time traces give the stated $E_h(0)$;
no trace condition is imposed on the resolved initial data.
Since $w_h(-h,t)=0$,
\[
 \|w_h(t)\|_{L^2(I_h)}
 \le Ch\|w_{h,x}(t)\|_{L^2(I_h)}.
\]
Young's inequality absorbs part of the coating dissipation,
leaving the cost
$Ch^2\|p_{h,t}\|_{L^2(I_h)}^2$.
Integration and \eqref{eq:flatdefect} prove
\eqref{eq:flatmain}.
Exterior Poincar\'e and the coating inequality give the field
estimates. Finally, \eqref{eq:flatreleasediff} yields the
cumulative-influx estimate, since
\[
 \sup_{0\le t\le T}|M[u_h](t)-M[U_h](t)|
 \le C_T\left(
 \|e_h\|_{L^\infty(0,T;L^2(I))}
 +\|e_h(\cdot,0)\|_{L^2(I)}
 +\|e_{h,x}\|_{L^2(0,T;L^2(I))}\right).
\]
\end{proof}

An explicit compatible prepared family is
\begin{equation}
\begin{gathered}
 B_h=\frac{\gamma_h(0)A(0)}
            {D_f/L+K\gamma_h(0)},\qquad
 U_{h,0}(x)=B_h(1-x/L),\\
 u_h(\cdot,0)=U_{h,0},\qquad
 m_h(\cdot,0)=p_h(\cdot,0).
\end{gathered}
\label{eq:preparedflat}
\end{equation}
The $H^2$ bound is uniform since $|B_h|\le |A(0)|/K$.
For a rectangular configuration with transversely constant
initial data and source, and homogeneous Neumann conditions
on the transverse edges, uniqueness identifies the continuum
solution with this one-dimensional problem. The transverse
measure multiplies the squared spatial norms and the total
cumulative influx.

\subsection{Two finite transfer resistances}

Let $k_i,k_o>0$ be time-independent, possibly depending on $h$,
and put
\[
 r_i=k_i^{-1},\qquad r_o=k_o^{-1},\qquad
 \gamma_h=(r_i+h/D+r_o)^{-1},\qquad
 J_h=\gamma_h\bigl(A-KU_h(0,t)\bigr).
\]
The resolved face laws are
\begin{equation}
\begin{aligned}
 -D(t)m_{h,x}(-h,t)
 &=k_i\bigl(A(t)-m_h(-h,t)\bigr),\\
 -D(t)m_{h,x}(0,t)
 &=k_o\bigl(m_h(0,t)-Ku_h(0,t)\bigr)
  =-D_fu_{h,x}(0,t).
\end{aligned}
\label{eq:flatkinbc}
\end{equation}
The reduced problem uses \eqref{eq:flat-robin} with this
$\gamma_h$. The reconstruction
\begin{equation}
 p_h(x,t)
 =A(t)-J_h(t)\left(r_i+\frac{x+h}{D(t)}\right)
 \label{eq:flatkinprofile}
\end{equation}
has constant normal flux $J_h$ and satisfies both kinetic
relations exactly with $U_h$ as its exterior field.
Indeed,
\[
 \begin{aligned}
  k_i\bigl(A-p_h(-h,t)\bigr)&=J_h,\\
  k_o\bigl(p_h(0,t)-KU_h(0,t)\bigr)&=J_h
  =-D_fU_{h,x}(0,t).
 \end{aligned}
\]
The prepared initialization in \eqref{eq:preparedflat} also applies
with the present $\gamma_h$ and $p_h$; its uniform initial $H^2$
bound is unchanged.

\begin{proposition}[Planar finite-transfer comparison]
\label{prop:finite}
Under \eqref{eq:flatdata}--\eqref{eq:flatN},
\eqref{eq:flatkinbc}, and compatible reduced initial data,
define $e_h,w_h,E_h$ using \eqref{eq:flatkinprofile}, and let
\[
\begin{split}
 D_h^{\mathrm{kin}}(t)
 ={}&D_f\|e_{h,x}(t)\|_{L^2(I)}^2
    +\frac{D(t)}K\|w_{h,x}(t)\|_{L^2(I_h)}^2\\
 &+\frac{k_i}{K}|w_h(-h,t)|^2
  +\frac{k_o}{K}|w_h(0,t)-Ke_h(0,t)|^2.
\end{split}
\]
Then
\begin{equation}
\begin{aligned}
 &\sup_{0\le t\le T}E_h(t)
  +\int_0^T D_h^{\mathrm{kin}}(t)\,dt\\
 &\qquad\le C_T\left[
 E_h(0)+\left(h^3+\frac{h^2}{k_i}\right)
                 \mathcal N_{\mathrm{fl}}^2\right].
\end{aligned}
\label{eq:finitekinerror}
\end{equation}
In particular,
\begin{equation}
\begin{aligned}
 &\|e_h\|_{L^\infty(0,T;L^2(I))}
  +\|e_h\|_{L^2(0,T;H^1(I))}
  +\sup_{0\le t\le T}|M[u_h](t)-M[U_h](t)|\\
 &\qquad\le C_T\left[
 E_h(0)^{1/2}
 +\left(h^{3/2}+\frac h{\sqrt{k_i}}\right)
                 \mathcal N_{\mathrm{fl}}\right].
\end{aligned}
\label{eq:flat-kinetic-outputs}
\end{equation}
With
\[
 \delta_h^{\mathrm{kin}}
 :=E_h(0)^{1/2}
 +\left(h^{3/2}+\frac h{\sqrt{k_i}}\right)
                \mathcal N_{\mathrm{fl}},
\]
the coating reconstruction also satisfies
\[
 \|w_h\|_{L^2(0,T;L^2(I_h))}
 \le C_T\min\left\{1,h+\sqrt{h/k_i}\right\}
               \delta_h^{\mathrm{kin}}.
\]
The constant is independent of $h,k_i,k_o$; the uniform data
assumption includes the compatible initial $H^2$ bound.
\end{proposition}

\begin{proof}
For fixed positive parameters, the resolved problem has the
weighted product mass space above and form, on
\[
 X_h=H^1(I_h)\times\{u\in H^1(I):u(L)=0\},
\]
given by
\begin{align*}
 a_h^{\mathrm{kin}}((m,u),(n,v))
 ={}&\frac DK(m_x,n_x)_{I_h}
    +D_f(u_x,v_x)_I
    +\frac{k_i}K m(-h)n(-h)\\
 &+\frac{k_o}K\bigl(m(0)-Ku(0)\bigr)
                 \bigl(n(0)-Kv(0)\bigr).
\end{align*}
Its load is
\[
 (f,v)_I+\frac{k_i}{K}A\,n(-h).
\]
The form is bounded and coercive for each fixed positive
parameter set. Coercive-form theory gives a unique weak
solution for arbitrary product $L^2$ initial data.
Uniformity of its existence constants in the kinetic
parameters is not needed in the following comparison.

Set
\[
 \theta_h(x,t)
 =\frac{r_i+(x+h)/D(t)}
        {r_i+h/D(t)+r_o},
 \qquad
 p_h=(1-\theta_h)A+\theta_h KU_h(0,t).
\]
Writing $s=(x+h)/h\in[0,1]$, $q_h=h/D$ and
$R_h=r_i+r_o+q_h$ gives
\[
 \partial_t\theta_h
 =\frac{q_h'}{R_h^2}\bigl((s-1)r_i+sr_o\bigr),
 \qquad q_h'=-\frac{D'}Dq_h.
\]
Since $q_h(r_i+r_o)\le R_h^2/4$, this formula controls the
variation of $\theta_h$ independently of both kinetic parameters.
Then
\[
 0\le\theta_h\le1,\qquad
 |\partial_t\theta_h|\le M_D,\qquad
 |(K\gamma_h)'|\le M_DK\gamma_h.
\]
Lemma~\ref{lem:flatreg} and the trace inequality give
\[
 \|p_{h,t}\|_{L^2(0,T;L^2(I_h))}^2
 \le C_T h\mathcal N_{\mathrm{fl}}^2
\]
with a parameter-independent constant.
In fact,
\[
 p_{h,t}=(1-\theta_h)A'+\theta_h K U_{h,t}(0,t)
       +(\partial_t\theta_h)\bigl(KU_h(0,t)-A\bigr),
\]
and each coefficient is bounded independently of $h,k_i,k_o$.
The pair $(p_h,U_h)$ satisfies both face laws exactly,
and its sole coating residual is $p_{h,t}$.
Subtraction gives
\[
 \frac12E_h'+D_h^{\mathrm{kin}}
 =-K^{-1}(p_{h,t},w_h)_{I_h}.
\]
The product-space Hilbert-triple identity justifies this test
for weak solutions, as in the ideal-partition proof. In particular,
the initial energy is the product-$L^2$ discrepancy, with no
initial face-law condition on the resolved fields.
The elementary interval estimate
\[
 \|w_h(t)\|_{L^2(I_h)}^2
 \le C\left(
 h|w_h(-h,t)|^2
 +h^2\|w_{h,x}(t)\|_{L^2(I_h)}^2
 \right)
\]
and Young's inequality absorb part of the inner kinetic and
coating gradient dissipation, at cost
\[
 C(h/k_i+h^2)\|p_{h,t}\|_{L^2(I_h)}^2.
\]
Integration proves \eqref{eq:finitekinerror}.
Exterior Poincar\'e and the difference of
\eqref{eq:flatrelease} give
\eqref{eq:flat-kinetic-outputs}, retaining the initial exterior
error as in \eqref{eq:flatreleasediff}.
The same interval estimate also gives the coating reconstruction
bound, because its time integral is bounded by
$C(h/k_i+h^2)\int_0^T D_h^{\mathrm{kin}}(t)\,dt$.
The time-supremum energy also bounds this coating norm by
$C_T\delta_h^{\mathrm{kin}}$; combining the two bounds gives
the stated minimum.
\end{proof}

\begin{remark}[Kinetic scaling and scope]
For uniformly bounded data and prepared initial states,
\eqref{eq:finitekinerror} guarantees convergence if
$h^2/k_i\to0$.
For fixed positive $k_i$, the stated exterior bound is
$O(h)$; the $h^{3/2}$ rate is recovered by this bound if
$k_i^{-1}=O(h)$.
The coating estimate above gives $O(h^{3/2})$ for fixed positive
$k_i$, and recovers $O(h^{5/2})$ when $k_i^{-1}=O(h)$.
These are bounds furnished by the present energy argument.
The absence of $k_o$ from the remainder reflects this
proof's use of the inner-face trace inequality;
$k_o$ remains in the nonnegative dissipation and in the
reduced resistance.
The proposition compares full and reduced problems with
the \emph{same} kinetic parameters. It does not establish
a finite-kinetics-to-ideal-partition limit.
Curved finite-transfer comparisons are outside the
present results.
\end{remark}


\section{Numerical assessment}
\label{sec:numerical}

We assess the compatible-$H^2$ estimate in
Theorem~\ref{cmp:thm:main} through three questions: whether the two
solvers are sufficiently resolved, whether the prepared-data errors
have the predicted thickness dependence, and how a resolved initial
discrepancy affects the comparison. The annular benchmark includes
curvature, time-dependent coating diffusivity and nonradial initial
data. Both exterior fields are computed on the same physical domain.

\subsection{Benchmark and compatible initial data}
\label{sec:num-benchmark}

All parameters are nondimensional. In polar coordinates
$(\rho,\theta)$, let
\[
 M_h=\{R<\rho<R+h\},\qquad D_h=\{R+h<\rho<L\},
 \qquad R=0.25,\quad L=0.75.
\]
We take
\begin{equation}
 \begin{gathered}
 D_{\mathrm f}=1,\quad K_{\mathrm{in}}=1,\quad K=K_{\mathrm{out}}=1.3,\\
 D_{\mathrm m}(t)=1+\tfrac12\sin(2\pi t),\quad
 A(t)=e^{-t},\quad f=0,\quad T=1.
 \end{gathered}
 \label{eq:num-data}
\end{equation}
Thus $D_{\mathrm m}$ remains between $0.5$ and $1.5$ independently
of thickness. The resolved coating has the inner trace $A(t)$ and
ideal partition and flux continuity at $\rho=R+h$. Both exterior
fields vanish at $\rho=L$. At the inner exterior boundary the
reduced solution satisfies
\[
 -D_{\mathrm f}\partial_\rho U_h
 +\frac{K D_{\mathrm m}(t)}h\left(U_h-\frac{A(t)}K\right)=0.
\]
The negative sign is due to the outward normal of $D_h$ pointing
toward the reservoir. The reconstructed coating concentration is
\begin{equation}
 p_h(\rho,\theta,t)
 =A(t)-\frac{\rho-R}{D_{\mathrm m}(t)}J_h(\theta,t),\qquad
 J_h=\frac{D_{\mathrm m}(t)}h
       \bigl(A(t)-K U_h(R+h,\theta,t)\bigr).
 \label{eq:num-reconstruction}
\end{equation}

To specify one compatible initial family, write
$[z]_0^1=\min(1,\max(0,z))$ and set
\begin{align*}
 \xi(\rho)&=[(\rho-0.31)/0.34]_0^1,
 &\chi(\rho)&=1-35\xi^4+84\xi^5-70\xi^6+20\xi^7,\\
 \zeta(\rho)&=[(\rho-0.35)/0.28]_0^1,
 &B(\rho)&=256\zeta^4(1-\zeta)^4.
\end{align*}
The reduced initial state is the restriction to $D_h$ of
\begin{equation}
 U_{h,0}(\rho,\theta)
 =\frac{\chi(\rho)}K
   \bigl(1+0.25 B(\rho)\cos(2\theta)\bigr).
 \label{eq:num-initial}
\end{equation}
For every thickness used below, this function equals $1/K$ in a
fixed neighborhood of $\Gamma_h$, has zero normal derivative there,
and vanishes near $\Gamma_D$. It is uniformly bounded in $H^2(D_h)$
and satisfies the initial Robin compatibility condition with
$J_h(\theta,0)=0$. For the prepared study we set
\[
 c_{\mathrm f,0}^h=U_{h,0},\qquad
 c_{\mathrm m,0}^h=p_h(\cdot,\cdot,0)\equiv1.
\]
The full weighted initial discrepancy $E_{h,0}$ is therefore zero,
also in the discrete representation on the common exterior mesh.

The angular perturbation makes the solution nonradial while retaining
a spatially uniform reservoir trace. The reconstruction remains affine
along each normal, with an angularly varying slope. The resolved coating
retains tangential diffusion; the reduced coating is represented by its
local normal resistance. Both angular modes contribute to concentration
and reconstruction errors. Only the angular mean contributes to total
influx integrated around the interface.

\subsection{Discretization, diagnostics, and verification}
\label{sec:num-method}

Circular geometry and radial material coefficients preserve the cosine
modes $0$ and $2$ of the chosen data. We represent these modes explicitly
and integrate their angular contributions analytically, with squared-norm
weights $2\pi$ and $\pi$, respectively. There is no angular truncation
error for these data. Each modal equation is discretized with continuous
cubic radial finite elements, using seven-point Gauss quadrature. The
angular diffusion term is retained in the radial stiffness matrix. The
coating and exterior meshes meet exactly at $\rho=R+h$, and the two
exterior solutions use identical exterior elements. No polygonal boundary
approximation or exterior-domain map enters the comparison.

The resolved finite-element variable is $q=c_{\mathrm m}^h/K$ in
the coating and $q=c_{\mathrm f}^h$ outside. Continuity of $q$ imposes
the partition condition. Its coating mass and diffusion contributions
carry the weights $K$ and $K D_{\mathrm m}(t)$, respectively. The
baseline spatial meshes have $128$ exterior elements and $12$ coating
elements. The graded main time nodes are
\[
 t_n=T(n/N)^2,\qquad 0\le n\le N,\qquad N=8192.
\]
Two backward-Euler half steps cover the first interval. Subsequent
steps use the trapezoidal rule, with diffusion matrices and loads
evaluated at their respective time endpoints. Both models use the
same time stages. The grading concentrates stages near the initial
time to resolve the coating time scale $h^2/D_{\mathrm m}$.

Put $e_h=c_{\mathrm f}^h-U_h$ and $w_h=c_{\mathrm m}^h-p_h$.
We report the absolute errors
\begin{equation}
 \begin{aligned}
 E_\infty&=\|e_h\|_{L^\infty(0,T;L^2(D_h))},&
 E_1&=\|e_h\|_{L^2(0,T;H^1(D_h))},\\
 E_{\mathrm m}&=\|w_h\|_{L^2(0,T;L^2(M_h))},&
 E_M&=\sup_{0\le t\le T}|M_{\mathrm{full}}^h(t)-M_{\mathrm R}^h(t)|.
 \end{aligned}
 \label{eq:num-errors}
\end{equation}
All spatial integrals use physical area, and $E_1$ includes both the
$L^2$ term and the gradient term. Numerically, time maxima are taken
over the initial value and all startup and main nodes. Time integrals
use positive quadrature consistent with backward Euler during startup
and the trapezoidal rule thereafter. Thus the reported quantities are
discrete approximations to the norms in \eqref{eq:num-errors}.

Cumulative exterior influx is recovered from the inner-boundary
reaction of the exterior weak residual and accumulated with the
time-stage weights. We check this result by evaluating the weak balance
\[
 M[u](t)=(u(t)-u(0),\Psi_h)_{D_h}
       +D_{\mathrm f}\int_0^t(\nabla u,\nabla\Psi_h)_{D_h}\,ds
\]
with the same time-stage weights, where $\Psi_h$ is the radial
finite-element interpolant of the cutoff $\chi$ on the exterior mesh.
This diagnostic concerns transfer across $\Gamma_h$; reservoir release
across the inner coating face also includes changes in coating storage.
The archived baseline prepared runs give a maximum difference below
$2\times10^{-12}$ between the two influx evaluations. This agreement
checks the discrete balance and the consistency of the flux recovery.

Solver verification uses exact and manufactured solutions, separately
from the full-versus-Robin comparison. Exact logarithmic steady
solutions check both spatial implementations, including partition,
interface measure and flux signs; exterior refinement gives limiting
orders approximately $4$ in $L^2$ and $3$ in $H^1$.
Manufactured transients check the time-stepping paths and give orders
approaching $2$. In addition to the constant-coating-coefficient check,
a full-solver manufactured transient uses the oscillating
$D_{\mathrm m}$ in \eqref{eq:num-data}, both angular modes and nonzero
interface flux over $0\le t\le1$; its last observed temporal order is
$2.001$. Manufactured coating sources are confined to solver
verification. The configurations and verification tables accompany
the code.

\subsection{Independent resolution checks}
\label{sec:num-resolution}

At every thickness, a joint refinement doubles the exterior and coating
element counts and the main time-grid count. At the largest and smallest
thicknesses, separate refinements vary each of these counts individually.
For the exterior errors, let
\[
 \eta_X=\frac{\|c_{\mathrm f}^{h,\mathrm{fine}}
                    -c_{\mathrm f}^{h,\mathrm{base}}\|_X
                +\|U_h^{\mathrm{fine}}-U_h^{\mathrm{base}}\|_X}
               {\|c_{\mathrm f}^{h,\mathrm{fine}}-U_h^{\mathrm{fine}}\|_X},
\]
where coarse fields are interpolated onto the finer radial grid.
The coating indicator uses the sum of the changes in the resolved
coating concentration and its reconstruction, divided by the finer
coating modeling error. The influx indicator is defined analogously
using the two cumulative influxes. Individual-solution changes are
examined because stability of the modeling difference alone could
conceal cancellation of shared discretization errors.

The comparisons use the nested main time nodes; the one unshared
startup half-step node is omitted. These indicators measure
interlevel changes and are not certified continuum-error bounds.

\begin{table}[tbp]
\centering\small
\begin{tabular}{r rrrr}
\toprule
$h$ & $\eta_\infty$ (\%) & $\eta_1$ (\%) & $\eta_{\mathrm m}$ (\%) & $\eta_M$ (\%) \\
\midrule
0.02 & 0.009165 & 0.012051 & 0.000210 & 0.000215 \\
0.01 & 0.032407 & 0.047472 & 0.000392 & 0.000824 \\
0.005 & 0.121616 & 0.188096 & 0.000754 & 0.003214 \\
0.0025 & 0.470922 & 0.748498 & 0.001479 & 0.012684 \\
0.00125 & 1.853143 & 2.985911 & 0.002931 & 0.050355 \\
\bottomrule
\end{tabular}
\caption{Joint-refinement indicators: sum of the changes in the two individual solutions divided by the corresponding finer modeling error, expressed as a percentage. Each refinement doubles the exterior and coating element counts and the time-grid count. These indicators are not certified discretization-error bounds.}
\label{tab:num-refinement}
\end{table}

Table~\ref{tab:num-refinement} gives the joint indicators. At the
smallest thickness they are $1.853\%$, $2.986\%$, $0.002931\%$, and
$0.05035\%$ for $E_\infty$, $E_1$, $E_{\mathrm m}$, and $E_M$,
respectively. All other joint checks give smaller values. At
$h=0.00125$, the time refinement uses $N=8192$, $16384$, and $32768$
on the baseline meshes. For each exterior solution, the interlevel
differences in $L^\infty_tL^2_x$ and $L^2_tH^1_x$ decrease by a factor
of approximately $4$ between successive refinements. With $128$,
$256$, and $512$ exterior elements at baseline time and coating
resolution, the $L^2_tH^1_x$ differences decrease by a factor of
approximately $8$. These checks support the resolution used for the
reported thickness trends. The supplied
refinement records retain separate solution changes as well as
changes in the four modeling errors.
An additional joint refinement of the perturbed-initial-data case at
$h=0.00125$ gives all four indicators below $0.66\%$; the relative
change in the initial-state contribution to cumulative influx is
below $1.1\times10^{-7}$. Its full audit is supplied with the code.

\subsection{Prepared-data thickness study}
\label{sec:num-prepared}

\begin{figure}[tbp]
 \centering
 \includegraphics[width=\linewidth]{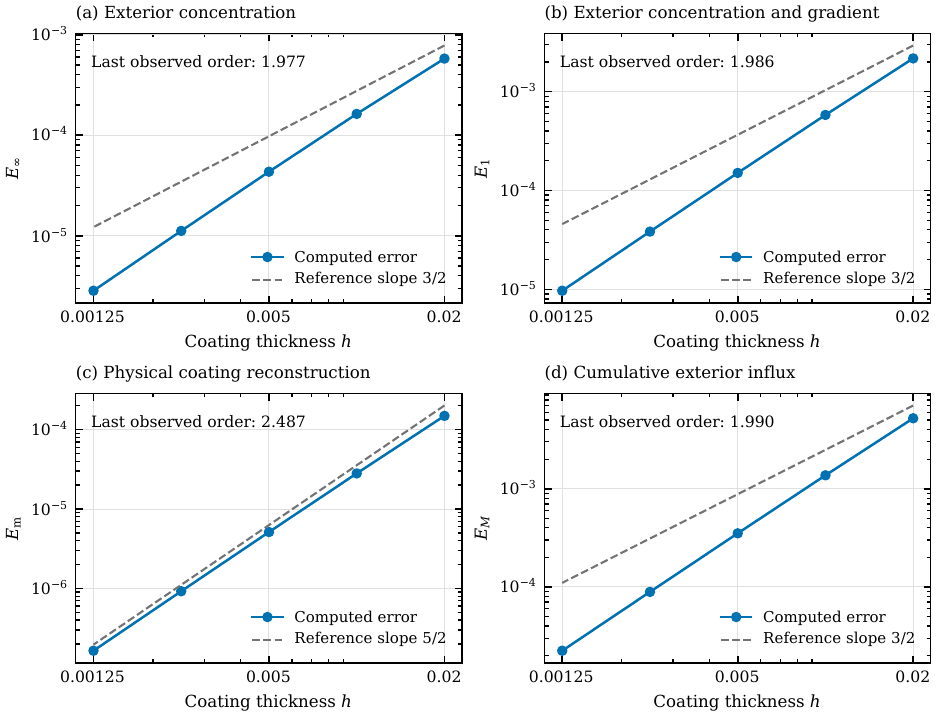}
 \caption{Compatible prepared-data errors on the same physical exterior domain.
 The dashed lines show reference slopes $3/2$ for the exterior and
 cumulative-influx errors and $5/2$ for the physical coating error.
 Their amplitudes are chosen only for visual comparison and are not
 theorem constants. Observed orders are calculated from consecutive
 thicknesses, without a fitted regression.}
 \label{fig:num-convergence}
\end{figure}

We use $h=0.02,0.01,0.005,0.0025,0.00125$. For an error $E$, the
order between consecutive thicknesses is
\[
 p_E=\frac{\log(E(h)/E(h/2))}{\log 2}.
\]
Table~\ref{tab:num-errors} and Figure~\ref{fig:num-convergence}
report the four errors. The last observed orders are $1.977$ for
$E_\infty$, $1.986$ for $E_1$, $2.487$ for $E_{\mathrm m}$, and
$1.990$ for $E_M$. The exterior and cumulative-influx errors thus
approach second order in this benchmark, while the physical coating
error approaches order $5/2$. The faster exterior and influx trends
are compatible with the theorem's $h^{3/2}$ upper bounds; they do
not establish stronger general rates or optimality.

\begin{table}[tbp]
\centering\small
\setlength{\tabcolsep}{3pt}
\begin{tabular}{r rr rr rr rr}
\toprule
$h$ & $E_\infty$ & $p_\infty$ & $E_1$ & $p_1$ & $E_{\mathrm m}$ & $p_{\mathrm m}$ & $E_M$ & $p_M$ \\
\midrule
0.02 & $5.788\!\times\!10^{-4}$ & -- & $2.169\!\times\!10^{-3}$ & -- & $1.489\!\times\!10^{-4}$ & -- & $5.210\!\times\!10^{-3}$ & -- \\
0.01 & $1.631\!\times\!10^{-4}$ & 1.827 & $5.811\!\times\!10^{-4}$ & 1.900 & $2.806\!\times\!10^{-5}$ & 2.408 & $1.368\!\times\!10^{-3}$ & 1.929 \\
0.005 & $4.339\!\times\!10^{-5}$ & 1.911 & $1.507\!\times\!10^{-4}$ & 1.947 & $5.130\!\times\!10^{-6}$ & 2.451 & $3.509\!\times\!10^{-4}$ & 1.963 \\
0.0025 & $1.119\!\times\!10^{-5}$ & 1.955 & $3.840\!\times\!10^{-5}$ & 1.973 & $9.226\!\times\!10^{-7}$ & 2.475 & $8.890\!\times\!10^{-5}$ & 1.981 \\
0.00125 & $2.843\!\times\!10^{-6}$ & 1.977 & $9.692\!\times\!10^{-6}$ & 1.986 & $1.645\!\times\!10^{-7}$ & 2.487 & $2.237\!\times\!10^{-5}$ & 1.990 \\
\bottomrule
\end{tabular}
\caption{Prepared-data comparison on the physical exterior domain. All errors are absolute and use physical area measures. Orders are computed between consecutive thicknesses; $E_{h,0}=0$ throughout.}
\label{tab:num-errors}
\end{table}

The ratio $E_{\mathrm m}/h^{5/2}$ increases from $2.631$ to $2.978$
over the sequence. Dividing the physical coating norm by $\sqrt h$
gives a quantity uniformly equivalent to its norm in fixed-thickness
normal coordinates; the corresponding observed rate approaches $2$.

The four output errors do not include the coating-gradient part of
the master estimate. To assess that part as well, define
\begin{equation}
 R_0(h)=\frac{\max_t\mathcal E_h(t)+\int_0^T\mathcal D_h(t)\,dt}{h^3}.
 \label{eq:num-energy-ratio}
\end{equation}
The prescribed data and the initial family are fixed. Thus this ratio
examines the $h^3$ dependence of the full weighted energy bound.
It increases from $12.499$ to $15.113$ as thickness decreases.
Coating dissipation contributes between $95.5\%$ and $99.7\%$ of the
total dissipation, explaining why this diagnostic adds information
to the exterior error plots. Figure~\ref{fig:num-scaled}(a) shows the
ratio. The additional flux-regularity and reconstruction-defect
indicators, with their definitions and refinement checks, are
retained in the numerical archive.

\subsection{Initial discrepancy and interpretation}
\label{sec:num-mismatch}

We keep the compatible reduced initial family
\eqref{eq:num-initial} and the initial coating concentration $1$.
We perturb only the resolved exterior initial concentration,
using the product of the radial functions $\chi$ and $B$ from
\eqref{eq:num-initial}:
\[
 c_{\mathrm f,0}^h=U_{h,0}+0.2h\chi B.
\]
The perturbation is supported away from both boundaries.
Since its support lies in every
$D_h$, its initial energy is
\begin{equation}
 E_{h,0}=0.04h^2\int_{D_h}(\chi B)^2\,dx
       \simeq 0.00226630\,h^2.
 \label{eq:num-mismatch}
\end{equation}
This is larger than the $O(h^3)$ preparation scale. The measured
$E_\infty$ equals $E_{h,0}^{1/2}\simeq0.0476057h$ to reported
precision. Since this norm includes the initial state, its first-order
trend primarily records the imposed initial discrepancy.

\begin{figure}[tbp]
 \centering
 \includegraphics[width=\linewidth]{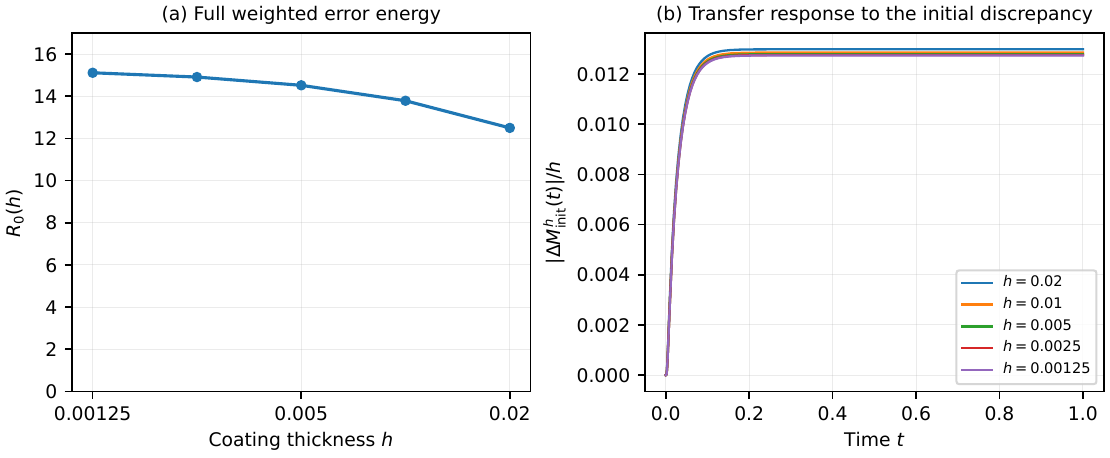}
\caption{Weighted energy and the response to a resolved initial
discrepancy. Panel (a) shows the prepared-data ratio $R_0$ in
\eqref{eq:num-energy-ratio}; the fixed data-norm factor is suppressed,
so its values are scaling diagnostics rather than analytical
constants. Panel (b) shows the absolute difference between the
cumulative exterior influxes in the perturbed and prepared resolved
runs, divided by $h$. The reduced reference is the same in both runs.
These curves are obtained by postprocessing the archived scalar
histories.}
 \label{fig:num-scaled}
\end{figure}

To examine its subsequent effect on transfer, we compare the two
resolved runs directly:
\[
 \Delta M_{\mathrm{init}}^h(t)
 :=M_{\mathrm{full,pert}}^h(t)-M_{\mathrm{full,prep}}^h(t).
\]
Their reduced reference is identical, so this difference isolates the
contribution of the changed resolved initial state to the
full-versus-Robin influx error. The quantity
$\sup_t|\Delta M_{\mathrm{init}}^h(t)|/h$ ranges from $0.012989$ to
$0.012744$, and the normalized time histories are close over the
thickness sequence; see Figure~\ref{fig:num-scaled}(b).
This displays an evolving transfer response at the scale
$E_{h,0}^{1/2}\asymp h$, beyond the initial maximum itself.
For the three smallest thicknesses, the perturbed exterior
$E_1/h$ values are $0.04685$, $0.03818$ and $0.03531$.
All these diagnostics use the already computed trajectories.

The numerical study concerns the compatible-$H^2$ ideal-partition
comparison on a constant-curvature geometry and a fixed finite time
interval. The resolved initial-discrepancy experiment retains the
compatible reduced initial state; it does not test the general
$H^1$ initialization result. A separate decay estimate for an initial
layer is outside the stated analytical results.

The reproducibility package contains the code, configurations,
verification checks, scalar histories and selected field coefficients.
The command \texttt{python reproduce.py full} regenerates the
$23$-case core study and compares its primary diagnostics with the
archived values using relative tolerance $5\times10^{-5}$ and absolute
tolerance $10^{-12}$. Additional verification and audit commands are
documented with the accompanying scripts.
Figures~\ref{fig:num-convergence} and~\ref{fig:num-scaled} and
Tables~\ref{tab:num-refinement} and~\ref{tab:num-errors} can be
regenerated from the archived numerical data without rerunning the
PDE solvers.

\section{Concluding remarks}
\label{sec:concluding-remarks}

We quantified the error of replacing a thin diffusive coating by a
time-dependent Robin condition on its outer face. Comparing both models
on the same physical exterior domain isolates the error due to this
replacement. On each fixed time interval, the estimates are uniform in
the coating thickness and control the exterior concentration, the affine
coating reconstruction, and the cumulative exterior influx. The general
estimate admits reduced \(H^1\) initial states with zero outer Dirichlet
trace and retains separate contributions from the resolved initial
discrepancy and the Robin-weighted reduced initial energy.

For compatible data, \eqref{eq:s4-physical-flux} gives bounds
independent of \(h\) on \(J_h\) in \(L^2(0,T;H^{3/2}(\Gamma_h))\)
and on \(\sqrt h\,\partial_tJ_h\) in \(L^2(0,T;L^2(\Gamma_h))\).
The relative variation
bound \(|\beta_h'|\leq C\beta_h\) for \(\beta_h(t)=KD_m(t)/h\) controls
the differentiated boundary term through the weighted Robin energy. For uniformly bounded,
Robin-compatible \(H^2\) reduced initial families and exactly prepared
resolved data, the resulting errors are \(O(h^{3/2})\) for the exterior
concentration and cumulative influx and \(O(h^{5/2})\) for the coating
reconstruction in the physical space--time \(L^2\) norm. The
curved-domain comparison treats ideal partition conditions, and the
finite-transfer result is planar.

In the prepared annular benchmark, the observed orders approach two
for the exterior and cumulative-influx errors and \(5/2\) for the coating
reconstruction error. These trends are consistent with the theoretical
bounds and are supported by spatial and temporal refinement checks. In
the separate initial-discrepancy experiment, the change in cumulative
influx induced by the exterior initial perturbation has similar time
histories across the tested thicknesses after division by \(h\). A natural extension of the planar finite-transfer result is to establish
thickness-uniform error estimates for curved coatings with finite
transfer resistances at both faces, where the effective Robin coefficient
can vary along the interface.

\section*{Data availability}
The code and data used to reproduce the numerical results reported in
this article are available on Zenodo at
\url{https://doi.org/10.5281/zenodo.24718747}.

\appendix
\section{Proof of the uniform elliptic Robin estimates}
\label{app:uniform-robin}

\begin{proof}[Proof of Lemma~\ref{lem:s4-elliptic}]
\emph{Uniform geometry and the energy bound.}
The maps $T_h$ in Lemma~\ref{lem:uniform-basic} have uniformly bounded
derivatives and inverse derivatives through order three. Indeed, the
$C^5$ boundary gives a $C^4$ normal-coordinate map on a fixed collar,
and $r\mapsto r+h\chi(r)$ has derivative bounded away from zero.
Here $\chi$ is fixed independently of $h$; its higher derivatives do not
introduce inverse powers of the coating thickness. Composing a finite
fixed-domain covering with $T_h$ gives charts $\kappa_h$ and inverse
charts bounded uniformly through order three. Since the boundary
components remain separated, choose the covering so that no chart meets
both $\Gamma_h$ and $\Gamma_D$. Chart sizes, cutoff derivatives,
overlap number, Jacobian bounds and Sobolev norm comparisons are uniform.

For each fixed $h,\beta$, the weak form is bounded on $V_h$ and is
coercive by uniform Poincar\'e. Its continuity bound may depend on $\beta$;
uniform continuity is not needed for existence. Testing by $z$ gives
\[
 D_f\|\nabla z\|_2^2+\beta\|z\|_{2,\Gamma_h}^2
 =(F,z)_{D_h}
 \le\tfrac12D_f\|\nabla z\|_2^2+C\|F\|_2^2.
\]
Consequently,
\begin{equation}
 \|z\|_{H^1(D_h)}^2+\beta\|z\|_{L^2(\Gamma_h)}^2
 \le C\|F\|_{L^2(D_h)}^2.
 \label{eq:s4-elliptic-energy}
\end{equation}
The proof below retains the weighted traces as well as the bulk
regularity. They are needed in the reconstruction stability and
regularized spatial-flux estimates.

\emph{Tangential second derivatives.}
We use tangential difference quotients as in
\cite[Sections 5.8.2 and 6.3]{Evans2010}, keeping the dependence on
$\beta$ explicitly. In a Robin chart, write $Q$ for a half-box,
$\Sigma$ for its flat boundary face, and $Z=z\circ\kappa_h$.
For test functions vanishing near the artificial faces,
\begin{equation}
 \int_Q\mathcal A\nabla Z\cdot\nabla\varphi
 +\beta\int_\Sigma\mu Z\varphi
 =\int_Q\widetilde F\varphi,
 \label{eq:s4-local-robin}
\end{equation}
where
\[
 \mathcal A=D_f|\det D\kappa_h|D\kappa_h^{-1}D\kappa_h^{-T},
 \qquad \widetilde F=|\det D\kappa_h|(F\circ\kappa_h),
\]
and $\mu$ is the surface Jacobian. Uniformly in $h$,
\begin{equation}
 \mathcal A\xi\cdot\xi\ge\lambda|\xi|^2,\qquad
 \mu\ge\mu_*>0,\qquad
 \|\mathcal A\|_{W^{2,\infty}(Q)}
 +\|\mu\|_{W^{2,\infty}(\Sigma)}\le C.
 \label{eq:s4-chart-coefficients}
\end{equation}
The transformed source has a uniform local $L^2$ bound, and an $H^1$
bound when $F\in H^1(D_h)$.

Choose nested half-boxes and a cutoff $\eta$ equal to one on the
smaller one and vanishing near the artificial faces of the larger one.
For $k<d$, let $\delta_q^k W(y)=[W(y+qe_k)-W(y)]/q$.
All shifts below stay in the larger patch for $|q|<q_0$, with $q_0$
independent of $h$. Set
\[
 X_q(W)=\|\eta\nabla\delta_q^kW\|_{L^2(Q)},\qquad
 Y_q(W)=\|\eta\delta_q^kW\|_{L^2(\Sigma)}.
\]
For each nonzero $q$, the test
$\varphi=-\delta_{-q}^k(\eta^2\delta_q^kZ)$ is admissible for an
$H^1$ solution. Discrete integration by parts and the product rule
\[
 \delta_q^k(\mu Z)=\mu_q\delta_q^kZ+(\delta_q^k\mu)Z
\]
give the positive principal terms
\[
 \int_Q\eta^2\mathcal A_q\nabla\delta_q^kZ\cdot\nabla\delta_q^kZ
 +\beta\int_\Sigma\mu_q\eta^2|\delta_q^kZ|^2,
\]
where $\mathcal A_q(y)=\mathcal A(y+qe_k)$ and similarly for $\mu_q$.
The bulk commutator and cutoff terms are bounded by
$\epsilon X_q(Z)^2+C_\epsilon\|Z\|_{H^1(Q)}^2$.
Here the norms of $Z$ on the right may be taken over the larger patch;
the bound $\|\delta_q^k Z\|_2\le C\|\partial_k Z\|_2$ controls the
cutoff terms. For the source,
\[
 \|\delta_{-q}^k(\eta^2\delta_q^kZ)\|_{L^2(Q)}
 \le C\bigl(X_q(Z)+\|Z\|_{H^1(Q)}\bigr),
\]
so no derivative of $\widetilde F$ is used at this stage.

The only Robin commutator is estimated with the same boundary weight
on both factors:
\begin{align*}
 \left|\beta\int_\Sigma(\delta_q^k\mu)Z\eta^2\delta_q^kZ\right|
 &\le C\bigl(\sqrt\beta\|Z\|_{L^2(\Sigma)}\bigr)
              \bigl(\sqrt\beta Y_q(Z)\bigr)\\
 &\le\epsilon\beta Y_q(Z)^2
       +C_\epsilon\beta\|Z\|_{L^2(\Sigma)}^2.
\end{align*}
Choose $\epsilon$ using only $\lambda$ and $\mu_*$ and absorb the
principal terms. Uniformly in $q,h,\beta$,
\begin{equation}
 X_q(Z)^2+\beta Y_q(Z)^2
 \le C\bigl(\|\widetilde F\|_{L^2(Q)}^2+\|Z\|_{H^1(Q)}^2
                 +\beta\|Z\|_{L^2(\Sigma)}^2\bigr).
 \label{eq:s4-first-difference}
\end{equation}
In particular, the right-hand side has a factor $\beta$, not $\beta^2$.
There is no division by $\beta$, and the argument includes $\beta=0$.
The difference-quotient characterization of weak derivatives gives all
second derivatives with at least one tangential index, and the weighted
first tangential derivatives of $g=Z|_\Sigma$.

The distributional equation $-\operatorname{div}(\mathcal A\nabla Z)
=\widetilde F$ gives
\begin{equation}
 \mathcal A_{dd}\partial_{dd}Z
 =-\widetilde F
  -\sum_{(i,j)\ne(d,d)}\mathcal A_{ij}\partial_{ij}Z
  -\sum_{i,j=1}^d(\partial_i\mathcal A_{ij})\partial_jZ.
 \label{eq:s4-normal-recovery}
\end{equation}
Every term on the right is now in $L^2$, and $\mathcal A_{dd}\ge\lambda$
recovers $\partial_{dd}Z$ with the same uniform bound. Dirichlet charts
use the tangential test with zero boundary trace and no Robin term;
interior charts use the usual difference quotients in all directions.
Summing over the finite covering and using
\eqref{eq:s4-elliptic-energy} proves \eqref{eq:s4-H2}. The zeroth-order
weighted trace in that energy bound supplies the lower-order part of
the full $H^1(\Gamma_h)$ norm.

\emph{Tangential third derivatives.}
Suppose now that $F\in H^1(D_h)$. On nested patches where the preceding
$H^2$ bound holds, let $W_k=\partial_k Z$, $k<d$.
Tangential differentiation of the weak equation gives
\begin{equation}
\begin{split}
 \int_Q\mathcal A\nabla W_k\cdot\nabla\varphi
 +\beta\int_\Sigma\mu W_k\varphi
 ={}&\int_Q\partial_k\widetilde F\,\varphi
      -\int_Q B_k\cdot\nabla\varphi
      -\beta\int_\Sigma b_k\varphi,\\
 B_k={}&(\partial_k\mathcal A)\nabla Z,\qquad
 b_k=(\partial_k\mu)g.
\end{split}
\label{eq:s4-differentiated-elliptic}
\end{equation}
This identity follows in distributions; $W_k\in H^1(Q)$ is already
known, and its trace is $\partial_k g$.
The coefficient bounds give
\[
 \|B_k\|_{H^1(Q)}\le C\|Z\|_{H^2(Q)},\qquad
 \|b_k\|_{H^1(\Sigma)}\le C\|g\|_{H^1(\Sigma)}.
\]
For $\ell<d$, test by
$-\delta_{-q}^\ell(\eta^2\delta_q^\ell W_k)$.
The source $\partial_k\widetilde F$ is treated as the $L^2$ source
above, without differentiating it again. Discrete integration by parts
places a difference quotient on $B_k$. Since $B_k\in H^1$, its terms
are bounded by
\[
 \epsilon\|\eta\nabla\delta_q^\ell W_k\|_2^2
 +C_\epsilon\bigl(\|B_k\|_{H^1(Q)}^2+\|W_k\|_{H^1(Q)}^2\bigr).
\]
The boundary remainders have the form
\[
 \beta\int_\Sigma
 \bigl((\delta_q^\ell\mu)W_k+\delta_q^\ell b_k\bigr)
                  \eta^2\delta_q^\ell W_k.
\]
Weighted Young's inequality bounds their absolute value by
\[
 \epsilon\beta\|\eta\delta_q^\ell W_k\|_{L^2(\Sigma)}^2
 +C_\epsilon\beta
       \bigl(\|\partial_k g\|_{L^2(\Sigma)}^2
                     +\|b_k\|_{H^1(\Sigma)}^2\bigr)
 \le\epsilon\beta\|\eta\delta_q^\ell W_k\|_{L^2(\Sigma)}^2
       +C_\epsilon\beta\|g\|_{H^1(\Sigma)}^2.
\]
After absorption and passage to the limit, on smaller nested patches,
\begin{align}
 &\sum_{k,\ell<d}\|\partial_\ell\nabla\partial_kZ\|_{L^2(Q_2)}^2
 +\beta\sum_{k,\ell<d}
       \|\partial_\ell\partial_kg\|_{L^2(\Sigma_2)}^2\notag\\
 &\qquad\le C\bigl(\|\widetilde F\|_{H^1(Q_1)}^2
       +\|Z\|_{H^2(Q_1)}^2+\beta\|g\|_{H^1(\Sigma_1)}^2\bigr).
 \label{eq:s4-third-tangential}
\end{align}
Thus all third derivatives with at least two tangential indices are
controlled. The weighted lower-order trace terms on the right have
already been bounded by \eqref{eq:s4-H2}.

\emph{Recovery of the remaining third derivatives.}
Write $R$ for the right-hand side of
\eqref{eq:s4-normal-recovery}. For each $k<d$, the distribution
$\partial_kR$ is in $L^2$: derivatives of $\widetilde F$ are available,
and every third derivative in
$\partial_k\sum_{(i,j)\ne(d,d)}\mathcal A_{ij}\partial_{ij}Z$
has at least two tangential indices. All other terms use only
coefficient derivatives through order two and derivatives of $Z$
through order two. Hence
\[
 \partial_k\partial_{dd}Z
 =\mathcal A_{dd}^{-1}
       \bigl(\partial_kR-(\partial_k\mathcal A_{dd})\partial_{dd}Z\bigr)
 \in L^2.
\]
This controls the third derivatives with one tangential and two normal
indices. It follows in turn that $\partial_dR\in L^2$: in its sum over
$(i,j)\ne(d,d)$ every third derivative has a tangential index and has
just been controlled. Finally,
\[
 \partial_{ddd}Z
 =\mathcal A_{dd}^{-1}
       \bigl(\partial_dR-(\partial_d\mathcal A_{dd})\partial_{dd}Z\bigr)
 \in L^2.
\]
These are distributional product identities with smooth bounded
coefficients. They require only $F\in H^1$, and do not assume $Z\in H^3$
before proving it.

Dirichlet patches use the same argument because tangential derivatives
have zero boundary trace. Interior patches have no boundary terms.
After summation and addition of the lower-order terms,
\begin{align*}
 \|z\|_{H^3(D_h)}^2+\beta\|z|_{\Gamma_h}\|_{H^2(\Gamma_h)}^2
 \le C\bigl(&\|F\|_{H^1(D_h)}^2+\|z\|_{H^2(D_h)}^2\\
             &+\beta\|z|_{\Gamma_h}\|_{H^1(\Gamma_h)}^2\bigr).
\end{align*}
Applying \eqref{eq:s4-H2} proves \eqref{eq:s4-H3}.
For $\beta=0$, the weighted terms vanish and the bulk $H^3$ estimate
also supplies the unweighted trace regularity.
Every constant used in localization, absorption and recovery depends
only on the uniform chart bounds, $D_f$ and the fixed geometric class.
Spatial constancy of $\beta$ prevents spatial derivatives of the Robin
parameter from entering the proof.
\end{proof}

\end{document}